\documentclass[11pt,a4paper]{article}

\usepackage[utf8]{inputenc}
\usepackage[T1]{fontenc}
\usepackage{lmodern}
\usepackage{microtype}
\usepackage{geometry}
\usepackage{amsmath,amssymb,amsthm,mathtools}
\usepackage{bm}
\usepackage{enumitem}
\usepackage{faktor}
\usepackage{hyperref}
\usepackage{subcaption}
\usepackage[capitalise,nameinlink]{cleveref}
\usepackage{graphicx}
\usepackage{xcolor}
\usepackage[numbers]{natbib}
\usepackage{algorithm}
\usepackage{algpseudocode}
\usepackage{cancel}
\usepackage{graphicx}
\usepackage{tikz}
\usetikzlibrary{positioning}

\title{\bf{A Variational Approach to Elastic Curve Optimization on Deforming Surfaces}}
\author{Tom Franke$^{1,}$\footnote{\texttt{franket@hsu-hh.de}} \, and Kathrin Welker$^{1,}$\footnote{\texttt{welker@hsu-hh.de}} }

\date{\small $^1$Helmut-Schmidt-University / University of the Federal Armed Forces Hamburg,\\ Holstenhofweg~85, 22043 Hamburg, Germany}

\theoremstyle{plain}
\newtheorem{theorem}{Theorem}[section]
\newtheorem{proposition}[theorem]{Proposition}
\newtheorem{lemma}[theorem]{Lemma}
\newtheorem{corollary}[theorem]{Corollary}

\theoremstyle{definition}
\newtheorem{definition}[theorem]{Definition}

\newtheorem{example}[theorem]{Example}

\newcommand{\R}{\mathbb{R}}

\newcommand{\Diff}{\operatorname{Diff}}
\newcommand{\Emb}{\operatorname{Emb}}
\newcommand{\Imm}{\operatorname{Imm}}
\newcommand{\Hor}{\operatorname{Hor}}
\newcommand{\Ver}{\operatorname{Ver}}

\newcommand{\dd}{\,\mathrm{d}}
\newcommand{\inner}[2]{\left\langle #1,#2 \right\rangle}
\newcommand{\norm}[1]{\left\lVert #1 \right\rVert}

\usepackage{ulem}

\begin{document}

\maketitle

\begin{abstract}
We study deformation-dependent elastic energies for curves constrained to lie on a prescribed family of deforming surfaces. The motivation comes from nonlinear flag shape spaces, whose elements can be interpreted as surfaces decorated with embedded curves. Instead of treating the full geodesic problem on the nonlinear flag space, we fix a smooth surface deformation $F_s\colon S^2\to\mathbb R^3$ and study paths of curves of the form $c(s,t)\coloneq F_s(u(s,t))$, where $s\in[0,1]$ is the deformation parameter and $t\in[0,1]$ is the curve parameter.
Using the square-root velocity transform, we define a deformation-constrained elastic energy and consider two optimization problems: matching prescribed initial and final curves, and optimizing an initial curve that is transported along the prescribed surface deformation. We derive the first variation of the energy and characterize the corresponding weak Sobolev gradients through boundary value problems. Based on a discrete covariant Sobolev-type metric on the reference sphere, we develop a path-straightening algorithm and illustrate its behavior through numerical experiments with different surface deformations.

\end{abstract}

\paragraph{Key words.}
Shape analysis, elastic metrics, deforming surfaces, Riemannian optimization

\paragraph{AMS subject classifications.} 
58D10,  
53A04,  
49Q10,  
65K10  


\section{Introduction}
\label{sec:introduction}

Shape analysis is concerned with the mathematical description, comparison, and classification of shapes. Depending on the application, a shape may be represented by a curve or a surface embedded in an ambient space, most commonly Euclidean space. Rather than studying curves and surfaces independently, a unified framework was introduced in \cite{Ciuclea2023, Haller2020} under the name of \textit{nonlinear flags}. In this setting, we consider a surface decorated with a curve that is constrained to lie on the surface.

The present paper focuses on a related but more specific problem. We assume that a prescribed deformation of surfaces is given and investigate the corresponding behavior of curve decorations constrained to these surfaces. This prescribed deformation may be obtained from observations, numerical simulations or a prescribed physical model, while the curve attached to the surfaces describes an additional geometric feature that has to be transported or compared throughout the deformation.
Such a comparison is achieved by equipping the corresponding space of admissible curves with a Riemannian metric. In general, however, the computation of geodesics with respect to infinite-dimensional Riemannian metrics is a challenging problem. A particularly useful class of metrics is given by the \textit{elastic metrics} introduced in \cite{Joshi2007, Joshi2007Novel, Srivastava2011}. These metrics measure both bending and stretching of curves and, for a certain choice of parameters, admit a convenient representation under the square-root velocity transform. In the transformed representation, the metric takes a simple $L^2$-type form , which considerably simplifies the computation of geodesics.

Elastic metrics were originally formulated for curves in Euclidean space, while intrinsic generalizations to curves in Riemannian manifolds have also been developed in \cite{LeBrigant2017, LeBrigant2019}. In the present work, we use the extrinsic Euclidean formulation of the elastic metric while restricting the admissible curves to lie on a prescribed family of surfaces. Our goal is therefore to construct and study a framework in which the curves remain constrained to the deforming surfaces, while their deformation is measured by a single extrinsic elastic energy in the ambient space.

The main contribution of this paper is a variational and numerical framework for elastic curve optimization along prescribed surface deformations. We formulate two classes of optimization problems, corresponding to the matching of prescribed endpoint curves and the optimization of an initial curve transported by the surface deformation. For both problems, we derive the first variation of the constrained elastic energy and characterize the corresponding Sobolev gradients through weak boundary-value problems. Furthermore, we develop a discrete path-straightening method based on a geometric Sobolev-type metric on the reference sphere and illustrate the resulting framework through numerical experiments.

The paper is organized as follows. In Section \ref{sec:flags-setup}, we introduce and motivate the geometric setting and the corresponding optimization domains. Section \ref{sec:elastic} recalls the elastic metric and the square-root velocity transform and discusses the aspects relevant to our setting. In Section \ref{sec:deformation-energy}, we formulate the two optimization problems and derive the corresponding elastic energy and its discrete counterpart. The numerical solution method and the resulting experiments for both problem classes are presented in Section \ref{sec:algorithm}. Finally, Section~\ref{sec:conclusion} summarizes the main findings and discusses possible directions for future work.

\section{From nonlinear flags to a prescribed-surface problem}
\label{sec:flags-setup}

The shape space of nonlinear flags provides a framework for describing geometric configurations in which curves are attached to surfaces. Therefore, it  couples the geometry of surface deformations with the geometry of curve evolutions in a natural way.

First, we briefly introduce some of the notation used in this paper in Subsection~\ref{subsec:Conventions}.
 In Subsection \ref{subsec:nonlinear-flags}, we recall the formulation of nonlinear flags following \cite{Ciuclea2023,Haller2020}.
Minimizing energies over evolutions of nonlinear flags is challenging since both, the surface and the curve, may vary and their geometries are intrinsically coupled. To obtain a more tractable setting, Subsection~\ref{subsec:surface-deformation} focuses on the case in which the surface evolution is prescribed. In this setting, the main modeling task is to control the evolution of curves along the given surface deformation.

\subsection{Conventions}
\label{subsec:Conventions}

Throughout this paper, it is assumed that the reader is familiar with basic (infinite) differential geometric concepts. Thus, we only introduce notation from differential geometry required in this paper; for detailed definitions, we refer to the literature, e.g., \cite{Lang,Lee,Michor2008,Schmeding2023}. 

For a smooth (possibly infinite-dimensional) Fréchet manifold $X$ we denote its tangent bundle by $TX$ and the tangent space at a point $p\in X$ by $T_pX$.  For a smooth map $f\colon X\to Y$ of Fréchet manifolds $X,Y$ and for $v\in T_pX$, $p\in X$, we denote the differential of $f$ in direction $v$ by $\dd f(p)[v]$. In the special case of $X=[0,1]^n$ with coordinates $(x_1,\ldots,x_n)$, we use the notation $f_{x_j}(x_1,\ldots,x_n)\coloneq \dd f(x_1,\ldots,x_n)[\partial_{x_j}]$ for partial derivatives.

We use the notation $\inner{\cdot}{\cdot}$ for the Euclidean inner product in $\R^n$ and $\left|\cdot\right|$ for its induced norm. Moreover, for all dimensions the $d$-dimensional sphere is denoted by $S^d\subset \R^{d+1}$. The round metric on $S^2$ is denoted by $g^{S^2},$ or if it is clear from the context, also by $\inner{\cdot}{\cdot}$ under the usual identification $TS^2\subset T\R^3\big|_{S^2}$. For a smooth map $u\colon[0,1]^2\to S^2$, we denote by $\nabla_s$ and $\nabla_t$ the covariant derivatives of sections of the pullback bundle $u^*TS^2$ along the respective coordinate directions, which are induced by the Levi-Civita connection of $g^{S^2}$.

We next introduce the notation for the spaces of embeddings and their quotients that will be used throughout the paper.
If a regular Lie group $G$ acts on $X$ we denote the orbit space by $X/G$ and the equivalence class of an element $p\in X$ by $\left[p\right]_G$, when the action is clear.
For a compact, connected and smooth manifold $M$ of dimension
$m \geq 1$ and  a connected and smooth manifold $N$ of dimension $n > m$, we define the regular Lie group of all diffeomorphisms of $M$ by $\Diff(M)$ and the Fréchet manifold of smooth embeddings of $M$ into $N$ by $\Emb(M,N)$.
The space of submanifolds of type $M$ in $N$ is denoted by $B_e(M,N) \coloneqq \Emb(M,N)/\Diff(M)$,	where $\Diff(M)$ acts by reparametrization on the right. As an abbreviation, elements of $B_e(M,N)$ are denoted by $\left[f\right]$ where $f\in\Emb(M,N)$ is a representative of the equivalence class. The quotient carries the structure of a Fréchet manifold and the projection
	\begin{align}
		\label{eq:principal-bundle}
		\Emb(M,N)\to B_e(M,N)
	\end{align}
is a principal $\Diff(M)$-bundle \cite{Michor2008}.
In this paper, we  consider mainly $M=S^1$ and $N=\R^3$, $M=S^2$ and $N=\R^3$ or $M=S^1$ and $N=S^2$.
	
\subsection{Shape space of nonlinear flags}
\label{subsec:nonlinear-flags}
A nonlinear flag consists of a surface in  Euclidean space together with a
distinguished curve on the corresponding surface.  Thus, it is given by a pair
$(\Sigma,C)$,
where $
C\subset \Sigma\subset \mathbb R^3$.

Following \cite{Ciuclea2023}, a nonlinear flag can be understood as an embedded surface together with an attached curve on the surface. If $\iota\colon S^1\to S^2$ is a fixed reference curve, e.g., the equator of the corresponding sphere, we define the group
\begin{align*}
    G
    \coloneqq
    \{\varphi\in \Diff(S^2)\colon\varphi(\iota(S^1))=\iota(S^1)\}
\end{align*}
of diffeomorphisms of $S^2$ that preserve the equator as a set.
The corresponding nonlinear flag space is then given by
\begin{align*}
    \mathcal{F}
   \coloneqq
    \Emb(S^2,\mathbb{R}^3)/G,
\end{align*}
where $G$ acts on $\Emb(S^2,\R^3)$ by composition on the right. Indeed, an embedding $f\in\Emb(S^2,\mathbb R^3)$ determines the pair $\bigl(f(S^2),(f\circ\iota)(S^1)\bigr)$ which is invariant under the action of $G$ as for all $\varphi\in G$ and all $f\in\Emb(S^2,\R^3)$ we have $(f\circ\varphi)(S^2)=f(S^2)$ and $(f\circ\varphi\circ\iota)(S^1)=(f\circ\iota)(S^1)$.
In this paper, we use an equivalent quotient description of the flag space that is given in \cite{Haller2020} by
\begin{align}
	\label{eq:associated-bundle}
	\mathcal{F}
	\simeq
	\left(\Emb(S^2,\R^3)\times B_e(S^1,S^2)\right)/\Diff(S^2)
	\to
	B_e(S^2,\R^3),
\end{align}
where the projection is given by
\begin{align*}
	[(f,[u])]_{\Diff(S^2)}
	\mapsto
	[f].
\end{align*}
The equivalence relation induced by $\Diff(S^2)$ on $\Emb(S^2,\R^3)\times B_e(S^1,S^2)$ is given by
\begin{align*}
	\left(f,[u]\right)\sim (f\circ\varphi,[\varphi^{-1}\circ u]),\quad\varphi\in\Diff(S^2).
	\end{align*}
Here $\mathcal{F}$ is regarded as an associated bundle to the principal bundle in \eqref{eq:principal-bundle} with $M=S^2$ and $N=\R^3$. Once an embedding $f\in\Emb(S^2,\mathbb R^3)$ is fixed, the attached curve can be described by a shape $\left[u\right]\in B_e(S^1,S^2)$ on the reference sphere.

In the following sections we consider open curves.
Thus, $S^1$ is replaced by the interval $[0,1]$ and
$\Diff(S^1)$ is replaced by the group of orientation-preserving
diffeomorphisms of the interval $[0,1]$ denoted by $\Diff_+([0,1])$.
The corresponding shape space framework for compact manifolds with boundary is analogous; see \cite{Gay-Balmaz2014}.

\subsection{Prescribed surface deformation}
\label{subsec:surface-deformation}
Optimizing paths in the full nonlinear flag space $\mathcal{F}$ requires the simultaneous control of two coupled geometric objects: the outer surface and the distinguished curve lying on it. In a general flag deformation, the evolution of the curve cannot be separated from the evolution of the surface since the curve
constraint changes with the surface itself. 
This coupling makes the minimization of the energy of a path in the flag space considerably more difficult.
Thus, in this paper, we consider a  restricted but geometrically natural setting. We prescribe the deformation of the outer surface and study the induced variational problem for the curve constrained to lie on this prescribed family of surfaces.
More precisely, the \textit{surface deformation} is given as a smooth map
\begin{align}
	\label{eq:F}
    F\colon[0,1]\times S^2\to \mathbb{R}^3,
    \quad
    (s,x)\mapsto F(s,x) = F_s(x),
\end{align}
where $F_s\in\Emb(S^2,\R^3)$ for all $s\in[0,1]$.

\begin{definition}
	Let $F$ be as in (\ref{eq:F}). Moreover, we define by $\Sigma_s\coloneqq F_s(S^2)$ the surface at time $s$.
	A path of open curves constrained to the deformation $F$ is a smooth map
$
		c\colon[0,1]\times [0,1]\to \mathbb{R}^3,
$
	such that
	\begin{itemize}
	\item[(i)] $c(s,\cdot)\in\Emb([0,1],\R^3)$ and 
	\item[(ii)] $c(s,t)\in \Sigma_s\, \forall s,t\in[0,1]$.
	\end{itemize}
	We call $s$ the \textit{deformation parameter} and $t$ the \textit{curve parameter}.
\end{definition}

\begin{figure}[htbp]
	\centering
	\resizebox{\textwidth}{!}{%
	\begin{tikzpicture}[
		>=stealth,
		every node/.style={inner sep=0pt}
		]
		
		\def\imgwidth{0.24\textwidth}
		
		\node at (-2,0) (surf0)
		{\includegraphics[width=\imgwidth,
			trim=2cm 1cm 2cm 1cm,clip]{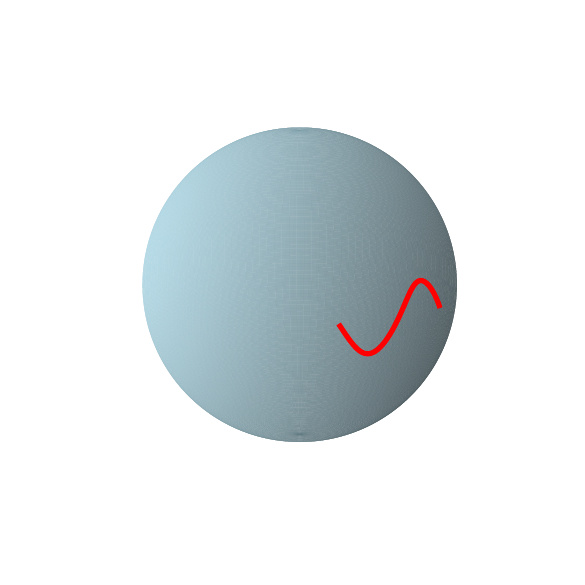}};
		
		\node at (3,0) (surfs)
		{\includegraphics[width=\imgwidth,
			trim=2.3cm 1.4cm 2.25cm 1.4cm,clip]{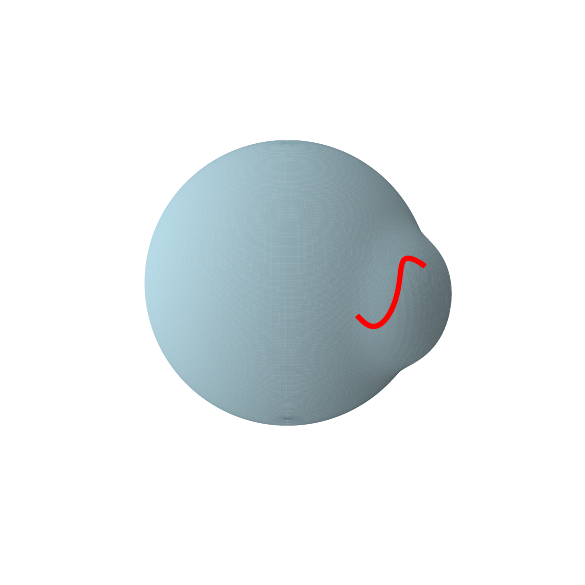}};
		
		\node at (8,0) (surf1)
		{\includegraphics[width=\imgwidth,
			trim=2.49cm 1.5cm 2.26cm 1.3cm,clip]{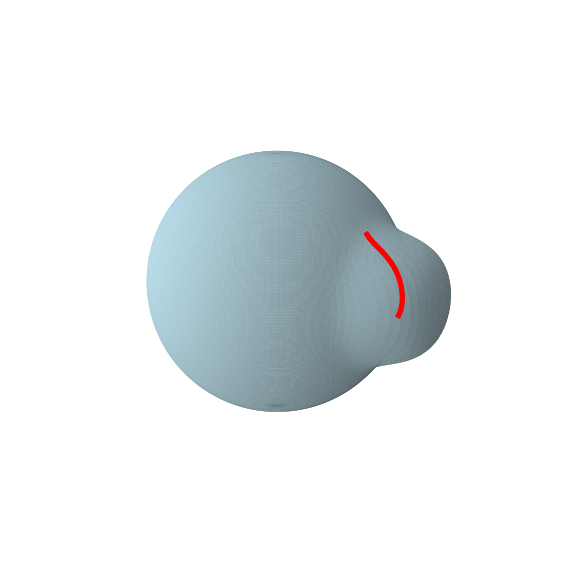}};
		
		\node at (-2,-1.9) {$\Sigma_0$};
		\node at (3,-1.9) {$\Sigma_s$};
		\node at (8,-1.9) {$\Sigma_1$};
		
		\node at (-2,-5) (sphere0)
		{\includegraphics[width=\imgwidth,
			trim=2cm 1cm 2cm 1cm,clip]{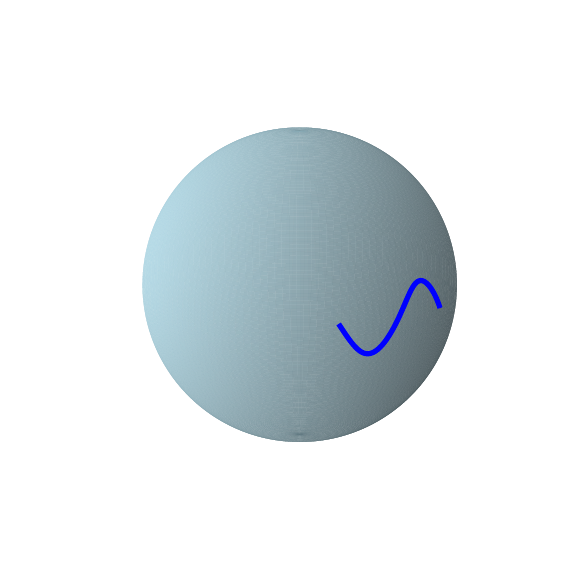}};
		
		\node at (3,-5) (spheres)
		{\includegraphics[width=\imgwidth,
			trim=2cm 1cm 2cm 1cm,clip]{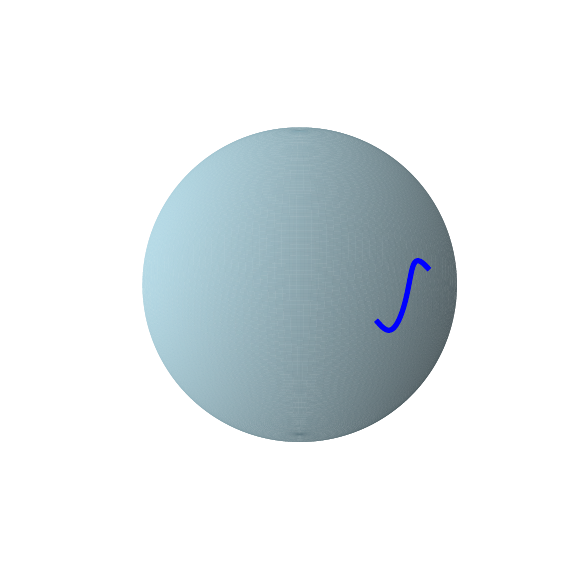}};
		
		\node at (8,-5) (sphere1)
		{\includegraphics[width=\imgwidth,
			trim=2cm 1cm 2cm 1cm,clip]{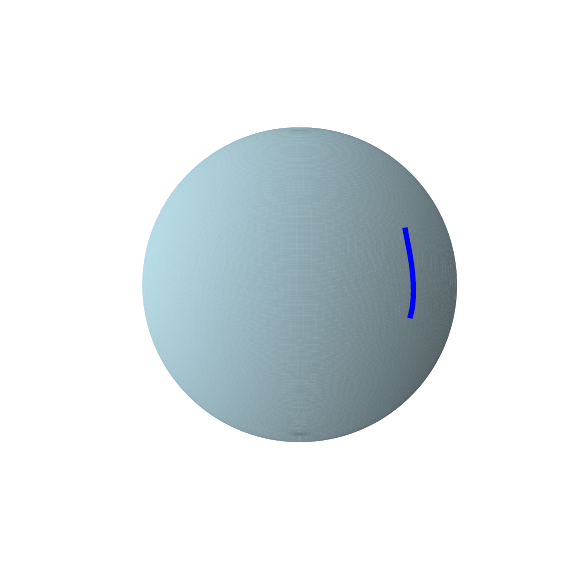}};
		
		\node[anchor=east,align=right] at (-4,0)
		{prescribed\\surfaces};
		
		\node[anchor=east,align=right] at (-4,-5)
		{reference\\sphere};
		
		\draw[->] (0,0) -- (1.2,0);
		\draw[->] (4.9,0) -- (6.1,0);
		
		\draw[->] (0,-5) -- (1.2,-5);
		\draw[->] (4.9,-5) -- (6.1,-5);
		
		\draw[<-] (-2,-2.2) -- node[right, xshift=5pt] {$F_0$} (-2,-3.2);
		\draw[<-] (3,-2.2) -- node[right, xshift=5pt] {$F_s$} (3,-3.2);
		\draw[<-] (8,-2.2) -- node[right, xshift=5pt] {$F_1$} (8,-3.2);
		
		\node at (-1.5,0.3) {$c(0,\cdot)$};
		\node at (3.5,0.3) {$c(s,\cdot)$};
		\node at (8.2,0.3) {$c(1,\cdot)$};
		
		\node at (-1.5,-4.7) {$u(0,\cdot)$};
		\node at (3.5,-4.7) {$u(s,\cdot)$};
		\node at (8.5,-4.7) {$u(1,\cdot)$};
		
	\end{tikzpicture}}
	
	\caption{Evolution of curves along a prescribed surface deformation.}
	\label{fig:prescribed-deformation}
\end{figure}

The associated-bundle description \eqref{eq:associated-bundle} separates a flag into an outer surface component and a curve component on the reference sphere.
 In the prescribed-deformation setting, this separation becomes explicit: every curve constrained to $\Sigma_s$ can be written as
\begin{align*}
	c(s,t)=F_s(u(s,t)),
	\quad
	u(s,t)\in S^2 .
\end{align*}
 Figure \ref{fig:prescribed-deformation} illustrates the reduction. As one can also see in Figure \ref{fig:prescribed-deformation},
the problem of deforming curves on moving surfaces is transferred to the problem of finding a path $s\mapsto u(s,\cdot)$ of curves on the fixed sphere $S^2$.

\section{Elastic metrics in Euclidean space}
\label{sec:elastic}

In this section, we establish the Euclidean elastic framework  (\cite{Joshi2007,Joshi2007Novel,Srivastava2011}) that we use in Section \ref{sec:deformation-energy} to measure curve deformations along prescribed surface deformations. Although the admissible curves in our framework are constrained to lie on surfaces, their deformation energy is evaluated extrinsically as an elastic deformation of curves in the ambient space $\R^3$. This viewpoint allows us to use the Euclidean square-root velocity transform (SRVT) and the corresponding simplified representation of the elastic metric. In this section, we formulate the corresponding SRVT.

In Subsection \ref{subsec:elastic-srvt}, we recall the elastic metric on immersed Euclidean curves and describe its relation to the square-root velocity transform. Since ambient translations do not preserve the prescribed surfaces in general,
we also include a basepoint term in the metric; see \cite{LeBrigant2017,Joshi2007,Srivastava2011}. Finally,  in Subsection \ref{subsec:horizontal-paths} we discuss the transition from parametrized to unparametrized curves and introduces horizontal paths, which are used to distinguish genuine shape changes from pure reparametrizations.

\subsection{Elastic metrics and the square-root velocity transform}
\label{subsec:elastic-srvt}
Throughout this paper, we denote the set of smooth immersions from the unit interval $[0,1]$ into $\R^3$ by
\begin{align}
	\label{def:M}
\mathcal{M}\coloneqq\Imm([0,1],\R^3) = \{c\in C^{\infty}([0,1],\R^3)\colon c_t(t)\neq 0\text{ for all } t\in[0,1]\}.
\end{align}
 It is an open submanifold of the Fréchet space  $C^{\infty}([0,1],\R^3)$ of smooth curves from $[0,1]$ to $\R^3$ (cf. \cite{Schmeding2023}). For $c\in\mathcal{M}$ its tangent space is given by 
\begin{align*}
	T_c\mathcal{M} = \{h\in C^{\infty}([0,1],T\R^3)\colon h(t)\in T_{c(t)}\R^3\} \simeq C^{\infty}([0,1],\R^3).
	\end{align*}
Following the standard
formulation in \cite{Srivastava2011}, the family of \textit{elastic metrics} is given  for $c\in\mathcal{M}$ and tangent vectors $h,k\in T_c\mathcal{M} \simeq C^{\infty}([0,1],\R^3)$ by
\begin{align}
	\label{eq:euclidean-elastic}
	G_{c}^{a,b}(h,k)=\int_0^1 a^2\inner{D_{\ell}h^\perp}{ D_{\ell}k^\perp}+b^2\inner{D_{\ell}h^\top}{D_{\ell}k^\top}\dd \ell,
\end{align}
where $a,b>0,\:D_{\ell}=\frac{1}{\left|c_t\right|}\partial_t$ and $\dd \ell=\left|c_t\right|\dd t.$ If we denote by $\tau = D_{\ell}c = \frac{c_t}{\left|c_t\right|}$ the unit tangent vector to $c$, we denote by $D_{\ell}h^\top=\inner{D_{\ell}h}{\tau}\tau$ the tangential part of $D_{\ell}(h)$ and by $D_{\ell}h^{\perp}=D_{\ell}h-D_{\ell}h^\top$ its normal part.

The bilinear form $G_c^{a,b}$ is invariant under orientation-preserving reparametrizations, but it is not positive definite on $T_c\mathcal M$. Indeed, every constant vector field $h(t)\equiv v\in \R^3$ satisfies $D_\ell h=0$ and therefore
$G_c^{a,b}(h,h)=0.$
Its kernel consequently consists of infinitesimal translations. One may remove this degeneracy by passing to curves modulo translations. In the prescribed-surface problem considered in Subsection \ref{subsec:constrained-energy}, however, ambient translations do not generally preserve the surface constraint. We therefore track the translational component by recording the position of the basepoint $c(0)$, which makes the resulting metric positive definite.

The \textit{square-root velocity transform} of $c$ is defined as
\begin{align}
	\label{eq:srvt}
	R\colon \mathcal{M}\to C^{\infty}([0,1],\R^3\setminus\{0\}),\quad
    q(t) = R(c)(t)
    =
    \frac{c_t(t)}{\sqrt{|c_t(t)|}}.
\end{align}
Conversely, after choosing a basepoint $c(0)$, a curve can be reconstructed from $q$ by \begin{align}
	 \label{eq:inverse-srvt}
	  c(t) = c(0) + \int_0^t q(x)|q(x)|\dd x.
\end{align} 
Thus, modulo translations, the inverse SRVT is given by 
\begin{align} 
	\label{eq:inverse_srvt}
	R^{-1}(q)(t) = \int_0^t q(x)|q(x)|\dd x.
\end{align}
The key advantage of the SRVT is that it pulls back the $L^2$-metric on $C^{\infty}([0,1],\R^3\setminus\{0\})$ given by
\begin{align*}
	G_q^{L^2}(f,g) = \int_0^1\inner{f(t)}{g(t)}\dd t,\quad f,g\in C^{\infty}([0,1],\R^3),
\end{align*}
to the elastic metric $G^{1,\frac{1}{2}}$ on $\mathcal{M}$ modulo translations. This turns the computation of elastic geodesics into the computation of straight lines (that do not pass the origin) in SRVT coordinates, modulo the translation degeneracy. In the prescribed-surface setting, however, translations are no longer a symmetry: translating a curve would generally move it off the prescribed surface. Thus, we will instead add a term to the metric that measures the translation of the curve separately. For $\lambda>0$ we define a Riemannian metric on $\mathcal{M}$ by $G=(G_c)_{c\in \mathcal{M}} $ with
\begin{align}
	\label{eq:metric}
	G_c(h,k) = \lambda\inner{h(0)}{k(0)} + \int_0^1 \inner{ D_{\ell}h^\perp}{D_{\ell}k^\perp}+ \frac{1}{4}\inner{D_{\ell}h^\top}{D_{\ell}k^\top}\dd \ell \quad (h,k\in T_c\mathcal{M}).
\end{align}
We call the first summand the \textit{basepoint term} and the integral the \textit{elastic term} of the metric.

\subsection{Reparametrization and horizontal paths}
\label{subsec:horizontal-paths}
We describe how the elastic metrics introduced in \eqref{eq:euclidean-elastic} induce a metric on unparametrized curves. Using the notation introduced above, the shape space of open Euclidean curves is
\begin{align*}
B_i([0,1],\mathbb R^3)
\coloneqq
\mathcal{M}/\Diff_+([0,1]),
\end{align*}
where the group $\Diff_+([0,1])$ acts on $\mathcal M$ defined in \eqref{def:M} from the
right. The metric $G=(G_c)_{c\in \mathcal{M}} $ with $G_c$ specified in \eqref{eq:metric} is invariant under this action. Indeed,
the elastic part is reparametrization invariant, and the basepoint term is preserved because every $\varphi\in\Diff_+([0,1])$ satisfies
$\varphi(0)=0$. It follows from \cite{Michor2008} that there exists a metric $\bar{G}$ on $B_i([0,1],\R^3)$ such that the projection
\begin{align*}
	\pi\colon \mathcal{M}\to B_i([0,1],\R^3)
\end{align*}
is a Riemannian submersion.
The \textit{vertical space} at $c\in\mathcal M$ is the tangent space to the reparametrization orbit and denoted by
\begin{align}
	\label{eq:ver}
\Ver_c
\coloneqq
\ker \dd\pi(c)
=
\left\{
m c_t :
m\in C^\infty([0,1],\mathbb R),
\ m(0)=m(1)=0
\right\}.
\end{align}
The \textit{horizontal space} is defined as the $G$-orthogonal complement of $\Ver_c$ and denoted by
\begin{align}
	\label{eq:hor}
\Hor_c
\coloneqq
\left\{
h\in T_c\mathcal M :
G_c(h,m c_t)=0
\text{ for all }
m\in C^\infty([0,1],\mathbb R),
\ m(0)=m(1)=0
\right\}.
\end{align}
Since $m(0)=0$ in \eqref{eq:ver} and \eqref{eq:hor}, the basepoint term in $G_c(h,m c_t)$ vanishes. Therefore, the
horizontal condition is determined by the elastic part of the metric. With this notation an explicit description of the Riemannian metric on $B_i([0,1],\R^3)$ is given by
\begin{align*}
	G_c(h,k) = \bar{G}_{\pi(c)}(\dd \pi(c)[h],\dd \pi(c)[k]).
\end{align*}
for all $h,k\in \Hor_c$.

For a path $s\mapsto c(s,\cdot)$ in $\mathcal{M}$, its velocity $c_s$ decomposes into horizontal and
vertical components, i.e.,
\begin{align*}
c_s(s)=c_s^{\Hor}(s)+c_s^{\Ver}(s).
\end{align*}
The vertical component $c_s^{\Ver}(s)\in \Ver_{c(s,\cdot)}$ corresponds only to a change of parametrization, whereas the horizontal component $c_s^{\Hor}(s)\in \Hor_{c(s,\cdot)}$ represents the actual motion in shape space for all $s\in[0,1]$. In particular, among all parametrized representatives of a path $[c(s,\cdot)]\in B_i([0,1],\R^3)$, the horizontal representative is used to compute the quotient length with respect to the metric $G$. Thus, horizontality is a natural condition even when the path is not an exact geodesic.

\begin{lemma}
	\label{lemma:horizontal-condition}
	Let $s\mapsto c(s,\cdot)$ be a smooth path in $\mathcal{M}$ and
	let $q(s,\cdot)=R(c(s,\cdot))$ for all $s\in[0,1]$, where $R$ is given in \eqref{eq:srvt}. Then the path is horizontal if and only if
	\begin{align*}
	\inner{q_s(s,t)}{q_t(s,t)}
	-
	\frac12\partial_t\left(\inner{q_s(s,t)}{q(s,t)}\right)
	=
	0,\quad \text{for all }s,t\in[0,1].
	\end{align*}
\end{lemma}

\begin{proof}
	By definition, the path $s\mapsto c(s,\cdot)$ is horizontal if and only if
	\begin{align}
		\label{eq:horizontal}
	G_{c(s,\cdot)}(c_s(s,\cdot),m(\cdot)\cdot c_t(s,\cdot))=0
	\end{align}
	for all $s\in[0,1]$ and all $m\in C^\infty([0,1],\mathbb R)$ with $m(0)=m(1)=0$. Since
	$m(0)=0$, the basepoint term in $G_{c(s,\cdot)}(c_s(s,\cdot),m(\cdot)\cdot c_t(s,\cdot))$ vanishes. Equation \eqref{eq:horizontal} is therefore equivalent to
	\begin{align*}
	0
	=
	\int_0^1
	\inner{q_s(s,t)}{dR(c(s,\cdot))[m(\cdot)\cdot c_t(s,\cdot)]}
	\dd t,\quad \text{for all }s\in[0,1].
	\end{align*}
	The differential of the SRVT in the vertical direction
	$\eta(s,\cdot)=m(\cdot)\cdot c_t(s,\cdot)$ is
	\begin{align*}
		\dd R(c(s,\cdot))[\eta(s,\cdot)]
		= \frac{\eta_t(s,\cdot)}{\sqrt{|c_t(s,\cdot)|}}
		-
		\frac12
		\frac{c_t(s,\cdot)}{|c_t(s,\cdot)|^{5/2}}
		\inner{c_t(s,\cdot)}{\eta_t(s,\cdot)}.
	\end{align*}
	Substituting $\eta_t(s,\cdot)=m_t(\cdot) c_t(s,\cdot)+m(\cdot) c_{tt}(s,\cdot)$ gives
	\begin{align*}
		&\dd R(c(s,\cdot))[\eta(s,\cdot)]\\
		&=
		\frac{m_t(\cdot) c_t(s,\cdot) + m(\cdot) c_{tt}(s,\cdot)}{\sqrt{|c_t(s,\cdot)|}}
		-
		\frac12
		\frac{c_t(s,\cdot)}{|c_t(s,\cdot)|^{5/2}}
		\inner{c_t(s,\cdot)}{m_t(\cdot) c_t(s,\cdot)+m(\cdot) c_{tt}(s,\cdot)}  \\
		&=
		m_t(\cdot)\frac{c_t(s,\cdot)}{\sqrt{|c_t(s,\cdot)|}}
		+
		m(\cdot)\frac{c_{tt}(s,\cdot)}{\sqrt{|c_t(s,\cdot)|}}
		-
		\frac12 m_t(\cdot)\frac{c_t(s,\cdot)}{\sqrt{|c_t(s,\cdot)|}}
		-
		\frac12 m(\cdot)
		\frac{c_t(s,\cdot)}{|c_t(s,\cdot)|^{5/2}}
		\inner{c_t(s,\cdot)}{c_{tt}(s,\cdot)}  \\
		&=
		\frac12 m_t(\cdot) q(s,\cdot)
		+
		m\cdot\left(
		\frac{c_{tt}(s,\cdot)}{\sqrt{|c_t(s,\cdot)|}}
		-
		\frac12
		\frac{c_t(s,\cdot)}{|c_t(s,\cdot)|^{5/2}}
		\inner{c_t(s,\cdot)}{c_{tt}(s,\cdot)}
		\right) \\
		&= m(\cdot) q_t(s,\cdot)+\frac12 m_t(\cdot) q(s,\cdot).
	\end{align*}
	Therefore,
	\begin{align*}
		0
		&=
		\int_0^1
		\inner{q_s(s,t)}{m(t) q_t(s,t)+\frac12 m_t(t) q(s,t)}
		\dd t \\
		&=
		\int_0^1
		m(t)\left(
		\inner{q_s(s,t)}{q_t(s,t)}
		-
		\frac12\partial_t\inner{q_s(s,t)}{q(s,t)}
		\right)
		\dd t,
	\end{align*}
	where the boundary term vanishes because $m(0)=m(1)=0$. Since this holds for
	all $m$, the proof is completed.
\end{proof}

\section{Deformation-constrained elastic energy}
\label{sec:deformation-energy}
In the previous section, the elastic metric was described for curves in
Euclidean space. We now restrict the admissible curve paths by a prescribed
surface deformation. Let $F$ be as in \eqref{eq:F}, and write
$\Sigma_s = F_s(S^2)$. Then, a path of curves constrained to the deforming surfaces
can  be represented by a smooth map $u(s,t)\in S^2$ with
$u_t(s,t)\neq 0$ via the identification
\begin{align*}
c(s,t)=F_s(u(s,t)).
\end{align*}
Although the prescribed-surface setting was introduced for embedded curves, we work with immersed curves from this point onward, in accordance with the elastic framework of the previous section.

We define the deformation-constrained energy for different admissible sets and formulate the resulting
minimization problems in Subsection \ref{subsec:constrained-energy}.
Then, in Subsection \ref{subsec:first-variation}, we derive the
first variation of the constrained energy. Finally, we discuss the metrics used to define the gradient for the gradient descent method in Section \ref{sec:algorithm}.

\subsection{The constrained energy}
\label{subsec:constrained-energy}
We denote the space of admissible paths by
\begin{align*}
\mathcal A
&\coloneqq
\left\{
u\in C^\infty([0,1]\times[0,1],S^2):
u_t(s,t)\neq 0\text{ for all }s,t\in[0,1]
\right\}
\end{align*}
with tangent space at $u\in\mathcal{A}$
\begin{align*}
	T_u\mathcal{A} = \left\{h\in C^\infty([0,1]\times[0,1],TS^2):h(s,t)\in T_{u(s,t)}S^2 \text{ for all }s,t\in[0,1]\right\}.
\end{align*}
Here, the condition $u_t(s,t)\neq 0$ is equivalent to $c_t(s,t)\neq 0$ for all $0\leq s,t\leq 1$ since $F_s$ is a diffeomorphism onto its image. We introduce two important subsets of $\mathcal{A}$:
\begin{itemize}
\item If the initial and final curve are fixed by $u_0\in\Imm([0,1],S^2)$ and  $u_1\in\Imm([0,1],S^2)$ we define the set
\begin{align*}
	\mathcal A_{u_0,u_1}
	\coloneqq
	\left\{
	u\in \mathcal{A}: u(0,\cdot)=u_0,\:u(1,\cdot)=u_1
	\right\}.
\end{align*}
It follows that the tangent space at $u\in\mathcal{A}_{u_0,u_1}$ can be expressed as
\begin{align*}
	T_u\mathcal{A}_{u_0,u_1} = \left\{h\in T_u\mathcal{A}: h(0,t)=h(1,t)=0\text{ for all }t\in[0,1]\right\}.
\end{align*}
\item We introduce the set
\begin{align*}
	\mathcal{A}_{\text{const}}\coloneqq\left\{ u\in\mathcal{A}: u_s(s,t)=0 \text{ for all }s,t\in[0,1]\right\}.
\end{align*}
Its tangent space is given by
\begin{align*}
	T_u\mathcal{A}_{\text{const}} = \left\{h\in T_u\mathcal{A}:h_s(s,t)=0\text{ for all }s,t\in[0,1]\right\}.
\end{align*}
\end{itemize}

The \textit{deformation-constrained elastic energy} of $u\in\mathcal{A}$ is
\begin{align}
	\label{eq:continuous-energy}
	E(u)
	=
	\frac{\lambda}{2}
	\int_0^1
	\left|c_s(s,0)\right|^2
	\dd s
	+
	\frac{1}{2}
	\int_0^1\int_0^1
	\left|q_s(s,t)\right|^2
	\dd t\dd s,
\end{align}
where $q=R(c)$ denotes the SRVT of $c$ specified in \eqref{eq:srvt}. Notice that the energy depends on the surface deformation $F$ which will be ommitted in the following. 

\paragraph{Optimization problem 1.}
Let $c_0$ and $c_1$ be fixed parametrized curves on $\Sigma_0$ and
$\Sigma_1$, represented by
\begin{align*}
c_0(t)=F_0(u_0(t)), \qquad c_1(t)=F_1(u_1(t)).
\end{align*}
The deformation-constrained matching problem of $c_0$ and $c_1$ is
\begin{align}
	\label{eq:parametrized-minimization}
\inf_{u\in \mathcal A_{u_{\scalebox{0.4}{$0$}},u_{\scalebox{0.4}{$1$}}}}
	E(u),
\end{align}
where $E(u)$ is given in \eqref{eq:continuous-energy}.

\paragraph{Optimization problem 2.}
Assume that we only have control over the choice of the
initial curve $c_0(t)=F_0(u_0(t))$. We consider the
minimization problem
\begin{align}
	\label{eq:initial-minimization}
	\inf_{u\in\mathcal A_{\mathrm{const}}} E(u),
\end{align}
where $E(u)$ is given in \eqref{eq:continuous-energy}.
Without additional constraints, this problem may have degeneracies, since the elastic term of the energy vanishes for curves shrinking towards a point.
To prevent degeneracies, we introduce a quadratic penalty term penalizing deviations from a prescribed initial curve length in the numerical experiments of Section \ref{sec:algorithm}.

Although shape analysis is oftentimes concerned with curves modulo reparametrization, we do not impose horizontality as an additional constraint in the present optimization problem. Instead, we use the horizontal condition from Subsection~\ref{subsec:horizontal-paths} to quantify the vertical component of a computed path. Given a path $s\mapsto c(s,\cdot)$, the horizontal defect is given for $q=R(c)$ by
\begin{align}
	\label{eq:horizontal-defect}
H(q)(s,t)
\coloneqq
\inner{q_s}{q_t}
-
\frac{1}{2}\partial_t\inner{q_s}{q}, \quad0\leq s,t\leq 1.
\end{align}
A horizontal path satisfies the condition
\begin{align*}
	H(q)\equiv 0.
\end{align*}
In Section \ref{sec:algorithm}, we use the horizontal defect as a diagnostic quantity to measure the amount of vertical motion along a computed path.

We take a look at an easy but nevertheless instructive example.

\begin{example}
	\label{example}
  Let $F_s = \operatorname{id}$ for all $s\in[0,1]$ and $\lambda=0$. We want to analyse the parametrized matching between two latitudinal curves on the sphere. For $A,B\in\left(0,\frac{\pi}{2}\right)$ we define
	\begin{align*}
		u(s,t)=c(s,t)=\begin{pmatrix}
			\cos \alpha(s) \cos\varphi(t)\\
			\cos \alpha(s) \sin\varphi(t)\\
			\sin \alpha(s)
		\end{pmatrix},
	\end{align*}
	where $\varphi\colon [0,1]\to [-\pi,\pi)$ is an orientation-preserving immersion (e.g. $\varphi_t(t)>0$) and $\alpha\colon[0,1]\to \R$ is smooth with $\alpha(0)=A$ and $\alpha(1)=B$.
	We obtain
	\begin{align*}
		c_t(s,t) =\cos\alpha(s) \varphi_t(t) \begin{pmatrix}
			-\sin\varphi(t) \\ \cos \varphi(t) \\ 0
		\end{pmatrix}
	\end{align*}
	and therefore
	\begin{align*}
		q(s,t)=\frac{c_t(s,t)}{\sqrt{\left|c_t(s,t)\right|}} = \sqrt{\cos \alpha(s)\cdot\varphi_t(t)}\begin{pmatrix}
			-\sin\varphi(t) \\ \cos \varphi(t) \\ 0
		\end{pmatrix} = \sqrt{\cos \alpha(s)} e(t).
	\end{align*}
	Since we just have to guarantee linearity in $s$ for the path in SRVT-variables we have the condition
	\begin{align*}
		\sqrt{\cos\alpha (s)} &= \sqrt{\cos A} + s \left(\sqrt{\cos B}- \sqrt{\cos A}\right)\\
		\iff \quad \cos \alpha (s) &= \left(\sqrt{\cos A} + s \left(\sqrt{\cos B}- \sqrt{\cos A}\right)\right)^2.
	\end{align*}
	In this case the constrained energy computes to
	\begin{align*}
	 E(u) &= \frac{1}{2}\int_0^1\int_0^1\left|q_s(s,t)\right|^2\dd t \dd s = \frac{1}{2}\int_0^1\int_0^1 \left(\sqrt{\cos B}- \sqrt{\cos A}\right)^2\left|e(t)\right|^2 \dd t\dd s \\
	&= \frac{\varphi(1)-\varphi(0)}{2}\left(\sqrt{\cos B}- \sqrt{\cos A}\right)^2
	\end{align*}
	Since in this case
	\begin{align*}
		q_s(s,t)=\left(\sqrt{\cos B}- \sqrt{\cos A}\right)e(t),\:q_t=\sqrt{\cos\alpha(s)}e_t(t)
	\end{align*}
	we conclude with
	\begin{align*}
		H(q)(s,t)
		&=\inner{q_s(s,t)}{q_t(s,t)}
		-
		\frac{1}{2}\partial_t\inner{q_s(s,t)}{q(s,t)}\\
		&= \left(\sqrt{\cos B}- \sqrt{\cos A}\right)\cdot \sqrt{\cos\alpha(s)}\inner{e(t)}{e_t(t)} \\&- \frac{1}{2}\partial_t\left( \left(\sqrt{\cos B}- \sqrt{\cos A}\right)\cdot \sqrt{\cos\alpha(s)}\inner{e(t)}{e(t)}\right)\\
		&= \left(\sqrt{\cos B}- \sqrt{\cos A}\right)\cdot \sqrt{\cos\alpha(s)}\left(\inner{e(t)}{e_t(t)}-\frac{1}{2}\partial_t\inner{e(t)}{e(t)}\right) = 0
	\end{align*}
	that the path is horizontal.
\end{example}

\subsection{Differential of the constrained energy}
\label{subsec:first-variation}
We first record several identities and notations needed to compute the differential of
the energy functional given in \eqref{eq:continuous-energy}.
For an admissible path $u\in\mathcal{A}$, the derivatives of the corresponding ambient curve $c(s,t)=F_s(u(s,t))$ are given by
\begin{align}
		\label{eq:c_s,t}
	c_t(s,t) &= \dd F_s(u(s,t))[u_t(s,t)],\notag\\
	c_s(s,t) &= \dd F_s(u(s,t))[u_s(s,t)] + \left(\partial_s F_s\right)(u(s,t)).
\end{align}
For a variation $\varepsilon\mapsto \tilde{u}(\varepsilon,s,t)$ of $u$ with $\tilde{u}(0,s,t)=u(s,t)$ and $\partial_{\varepsilon}\tilde{u}(\varepsilon,s,t)|_{\varepsilon=0}=h(s,t)\in T_{u(s,t)}S^2$ we have 
\begin{align}
	\label{eq:variation_c}
	\eta(s,t)\coloneq  \:&\partial_{\varepsilon}\tilde{c}(\varepsilon,s,t)|_{\varepsilon=0} = \dd F_s(u(s,t))[h(s,t)],\notag\\
	\eta_s(s,t)=\:&\partial_{\varepsilon}\tilde{c}_s(\varepsilon,s,t)|_{\varepsilon=0} = \left(\partial_{\varepsilon} \tilde{c}(\varepsilon,s,t)|_{\varepsilon=0} \right)_s
\end{align}
For the SRVT $q(s,t)=R(c(s,\cdot))(t)$ given in \eqref{eq:srvt} we obtain
\begin{align}
	\label{eq:variation_q}
	\zeta(s,t)\coloneq\:&\partial_{\varepsilon}\tilde{q}(\varepsilon,s,t)|_{\varepsilon=0} = \dd R(c(s,\cdot))[\eta(s,\cdot)](t),\notag\\
	\zeta_s(s,t)=\:&\partial_{\varepsilon}\tilde{q}_s(\varepsilon,s,t)|_{\varepsilon=0} = \left(\partial_{\varepsilon} \tilde{q}(\varepsilon,s,t)|_{\varepsilon=0} \right)_s
\end{align}
The differential of $R$ is given by
\begin{align}
	\label{eq:srvt-differential}
	\dd R(c(s,\cdot))[\eta(s,\cdot)](t)
	=
	\frac{\eta_t(s,t)}{\sqrt{\left|c_t(s,t)\right|}}
	-
	\frac{c_t(s,t)}{2\left|c_t(s,t)\right|^{5/2}}
	\inner{c_t(s,t)}{\eta_t(s,t)}.
\end{align}
This differential is well defined since we are dealing with immersed curves and therefore $c_t(s,t)\neq0$.
For $x\in S^2$ the adjoint of $\dd F_s(x)$ is given for all $v\in T_xS^2$ and for all $w\in\R^3$ implicitly by 
\begin{align}
	\label{eq:adjoint}
	\inner{\dd F_s(x)[v]}{w} = g_x^{S^2}(\dd F_s^*(x)\left[w\right],v).
\end{align}
For $s,t\in[0,1]$ we define the linear map
\begin{align}
	\begin{split}
	A(s,t)\colon \R^3&\to\R^3,\\
	v &\mapsto A(s,t) v
	\coloneqq
	\frac{v}{\sqrt{\left|c_t(s,t)\right|}}
	-
	\frac{c_t(s,t)}{2\left| c_t(s,t)\right|^{5/2}}\inner{c_t(s,t)}{v}.
	\end{split}
	\label{eq:A}
\end{align}
Notice that $A(s,t)$ is precisely the differential of the scaling map
\begin{align*}
	\operatorname{sc}_{w}\colon \R^3 &\to \R^3,\\
	w&\mapsto \frac{w}{\sqrt{\left|w\right|}}
\end{align*}
evaluated at $w=c_t(s,t)$, compare \cite[Proposition~5.17]{Schmeding2023}. Then,
\begin{align}
	\label{eq:dRc}
	\dd R(c(s,\cdot))[\eta(s,\cdot)](t)= \zeta(s,t)=A(s,t)\eta_t(s,t) \quad \text{ for all }s,t\in[0,1].
\end{align}
The following lemma will be used in the derivation of the differential of the energy functional~\eqref{eq:continuous-energy}.
\begin{lemma}
	\label{lem:Ac-self-adjoint}
	For all $s,t\in[0,1]$ the linear map $A(s,t)$ given in \eqref{eq:A} is self-adjoint with respect to the Euclidean inner product. Hence, for all $v\in\R^3$ we have:
	\begin{align}
		\label{eq:lemAc-self-adjoint}
		\inner{\zeta(s,t)}{v}
		=
		\inner{\eta_t(s,t)}{A(s,t)v} 
	\end{align}
\end{lemma}

\begin{proof}
	For $v,w\in\mathbb R^3$ and $s,t\in [0,1]$ we have
	\begin{align}
		\begin{split}
			\inner{A(s,t)v}{w}
			&=
			\inner{	\frac{v}{\sqrt{\left|c_t(s,t)\right|}}
				-
				\frac{c_t(s,t)}{2\left| c_t(s,t)\right|^{5/2}}\inner{c_t(s,t)}{v}}{w}\\
			&=
			\frac{1}{\sqrt{\left|c_t(s,t)\right|}}\inner{v}{w}
			-
			\frac{1}{2\left|c_t(s,t)\right|^{5/2}}
			\inner{c_t(s,t)}{v}\inner{c_t(s,t)}{w}  \\
			&=
			\inner{v}{A(s,t)w}.
			\end{split}
			\label{eq:proof-Ac-self-adjoint}
	\end{align}
Therefore, $A(s,t)$ is self-adjoint.
From this fact, we get the identity \eqref{eq:lemAc-self-adjoint} thanks to equation \eqref{eq:dRc}.
\end{proof}
We now compute the differential of the energy \eqref{eq:continuous-energy}.
\begin{proposition}
	\label{prop:first-variation}
	Let $u\in\mathcal{A}$ and let $h\in T_u\mathcal{A}$. Moreover, let
	$A(s,t)$ be given as in \eqref{eq:A} for all $s,t\in[0,1]$. Then the energy $E$ defined in \eqref{eq:continuous-energy} is smooth and the  differential of $E$  is given by 
	
	\begin{align}
		\dd E(u)[h]
		&=
		\int_0^1\int_0^1
		g_{u(s,t)}^{S^2}\left(
		h(s,t),
		\dd F_s^*(u(s,t))
		\left[
		\partial_t\left(A(s,t)q_{ss}(s,t)
		\right)
		\right]\right)
		\dd t\,\dd s
		\notag\\
		&\quad+
		\int_0^1
		g_{u(s,0)}^{S^2}\left(
		h(s,0),
		\dd F_s^*(u(s,0))
		\left[
		A(s,0)q_{ss}(s,0)
		-\lambda c_{ss}(s,0)
		\right]
		\right)
		\dd s
		\notag\\
		&\quad-
		\int_0^1
		g_{u(s,1)}^{S^2}\left(
		h(s,1),
		\dd F_s^*(u(s,1))
		\left[
		A(s,1)q_{ss}(s,1)
		\right]
		\right)
		\dd s
		\notag\\
		&\quad+
		\int_0^1
		g_{u(0,t)}^{S^2}\left(
		h(0,t),
		\dd F_0^*(u(0,t))
		\left[
		\partial_t\left(A(0,t)q_s(0,t)\right)
		\right]
		\right)
		\dd t
		\notag\\
		&\quad-
		\int_0^1
		g_{u(1,t)}^{S^2}\left(
		h(1,t),
		\dd F_1^*(u(1,t))
		\left[
		\partial_t\left(A(1,t)q_s(1,t)\right)
		\right]
		\right)
		\dd t
		\notag\\
		&\quad+
		g_{u(0,0)}^{S^2}\left(
		h(0,0),
		\dd F_0^*(u(0,0))
		\left[
		A(0,0)q_s(0,0)
		-\lambda c_s(0,0)
		\right]
		\right)
		\notag\\
			\end{align}
				\begin{align}
		&\quad-
		g_{u(0,1)}^{S^2}\left(
		h(0,1),
		\dd F_0^*(u(0,1))
		\left[
		A(0,1)q_s(0,1)
		\right]
		\right)
		\notag\\
		&\quad+
		g_{u(1,0)}^{S^2}\left(
		h(1,0),
		\dd F_1^*(u(1,0))
		\left[
		\lambda c_s(1,0)
		-A(1,0)q_s(1,0)
		\right]
		\right)
		\notag\\
		&\quad+
		g_{u(1,1)}^{S^2}\left(
		h(1,1),
		\dd F_1^*(u(1,1))
		\left[
		A(1,1)q_s(1,1)
		\right]
		\right).
		\label{eq:first-variation-general}
	\end{align}

\end{proposition}

\begin{proof}
	Since $F\colon [0,1]\times S^2\to \R^3$ is smooth and the metric \eqref{eq:metric} is a smooth Riemannian metric, the geodesic energy function $E$ is smooth.
	
	Let $u\in\mathcal A$ and $h\in T_u\mathcal A$. In the following, we will use the notations from the beginning of Subsection \ref{subsec:first-variation}. 
	Using equation \eqref{eq:variation_c} and \eqref{eq:variation_q}, differentiating the energy \eqref{eq:continuous-energy} yields
	\begin{align*}
		\dd E(u)[h]
		&=
		\lambda 
		\int_0^1
		\inner{c_s(s,0)}{\eta_s(s,0)}
		\dd s
		+
		\int_0^1\int_0^1
		\inner{q_s(s,t)}{\zeta_s(s,t)}
		\dd t\,\dd s.
	\end{align*}
	Integration by parts with respect to the path parameter $s$ gives
	\begin{align}
		\label{eq:differential_first_step}
		\dd E(u)[h]
		&=
		\lambda
		\Big[
		\inner{c_s(s,0)}{\eta(s,0)}
		\Big]_{s=0}^{s=1}
		-
		\lambda 
		\int_0^1
		\inner{c_{ss}(s,0)}{\eta(s,0)}
		\dd s
		\notag\\
		&\quad
		+
		\Big[
		\int_0^1
		\inner{q_s(s,t)}{\zeta(s,t)}
		\dd t
		\Big]_{s=0}^{s=1}
		-
		\int_0^1\int_0^1
		\inner{q_{ss}(s,t)}{\zeta(s,t)}
		\dd t\,\dd s.
	\end{align}
	The first and second summand read as
	\begin{align}
		\label{eq:differential1+2}
		&\lambda
		\Big[
		\inner{c_s(s,0)}{\eta(s,0)}
		\Big]_{s=0}^{s=1}
		-
		\lambda 
		\int_0^1
		\inner{c_{ss}(s,0)}{\eta(s,0)}
		\dd s\notag\\
		=\quad&g_{u(1,0)}^{S^2}(h(1,0),\dd F_1^*(u(1,0))\left[\lambda c_s(1,0)\right])
		-g_{u(0,0)}^{S^2}(h(0,0),\dd F_0^*(u(0,0))\left[\lambda c_s(0,0)\right])\\
		&-\int_0^1 g_{u(s,0)}^{S^2}(h(s,0),\dd F_s^*(u(s,0))\left[\lambda c_{ss}(s,0)\right])\dd s
	\end{align}
	By Lemma \ref{lem:Ac-self-adjoint} and equation  \eqref{eq:dRc} we have for all $s,t\in[0,1]$ that
	\begin{align*}
		\inner{q_{ss}(s,t)}{\zeta(s,t)}
		=
		\inner{\eta_t(s,t)}{A(s,t)q_{ss}(s,t)}.
	\end{align*}
	Hence, integrating by parts with respect to the curve parameter $t$,
	we obtain for the third and fourth summand of equation \eqref{eq:differential_first_step}, that
	\begin{align}
		\label{eq:differential3+4}
		&\Big[
		\int_0^1
		\inner{q_s(s,t)}{\zeta(s,t)}
		\dd t
		\Big]_{s=0}^{s=1}
		-
		\int_0^1\int_0^1
		\inner{q_{ss}(s,t)}{\zeta(s,t)}
		\dd t\,\dd s
		\notag\\
		&=
		\Big[
		\int_0^1
		\inner{\eta_t(s,t)}{A(s,t)q_s(s,t)}
		\dd t
		\Big]_{s=0}^{s=1}
		-
		\int_0^1\int_0^1
		\inner{\eta_t(s,t)}{A(s,t)q_{ss}(s,t)}
		\dd t\,\dd s
		\notag\\
		&=
		\Big[
		\Big[
		\inner{\eta(s,t)}{A(s,t)q_s(s,t)}
		\Big]_{t=0}^{t=1}
		\Big]_{s=0}^{s=1}
		\notag\\
		&\quad-
		\Big[
		\int_0^1
		\inner{\eta(s,t)}
		{\partial_t\big(A(s,t)q_s(s,t)\big)}
		\dd t
		\Big]_{s=0}^{s=1}
		\notag\\
		&\quad+
		\int_0^1\int_0^1
		\inner{\eta(s,t)}
		{\partial_t\big(A(s,t)q_{ss}(s,t)\big)}
		\dd t\,\dd s
		\notag\\
		&\quad+
		\int_0^1
		\inner{\eta(s,0)}
		{A(s,0)q_{ss}(s,0)}
		\dd s
		-
		\int_0^1
		\inner{\eta(s,1)}
		{A(s,1)q_{ss}(s,1)}
		\dd s
		\notag
			\end{align}
		\begin{align}
		&=
		\int_0^1\int_0^1
		g_{u(s,t)}^{S^2}\left(
		h(s,t),
		\dd F_s(u(s,t))^*
		\left[
		\partial_t\big(A(s,t)q_{ss}(s,t)\big)
		\right]
		\right)
		\dd t\,\dd s
		\notag\\
		&\quad+
		\int_0^1
		g_{u(s,0)}^{S^2}\left(
		h(s,0),
		\dd F_s(u(s,0))^*
		\left[A(s,0)q_{ss}(s,0)\right]
		\right)
		\dd s
		\notag\\
		&\quad-
		\int_0^1
		g_{u(s,1)}^{S^2}\left(
		h(s,1),
		\dd F_s(u(s,1))^*
		\left[A(s,1)q_{ss}(s,1)\right]
		\right)
		\dd s
		\notag\\
		&\quad+
		\int_0^1
		g_{u(0,t)}^{S^2}\left(
		h(0,t),
		\dd F_0(u(0,t))^*
		\left[
		\partial_t\big(A(0,t)q_s(0,t)\big)
		\right]
		\right)
		\dd t
		\notag\\
		&\quad-
		\int_0^1
		g_{u(1,t)}^{S^2}\left(
		h(1,t),
		\dd F_1(u(1,t))^*
		\left[
		\partial_t\big(A(1,t)q_s(1,t)\big)
		\right]
		\right)
		\dd t
		\notag\\
		&\quad+
		g_{u(0,0)}^{S^2}\left(
		h(0,0),
		\dd F_0(u(0,0))^*
		\left[A(0,0)q_s(0,0)\right]
		\right)
		\notag\\
		&\quad-
		g_{u(0,1)}^{S^2}\left(
		h(0,1),
		\dd F_0(u(0,1))^*
		\left[A(0,1)q_s(0,1)\right]
		\right)
		\notag\\
		&\quad-
		g_{u(1,0)}^{S^2}\left(
		h(1,0),
		\dd F_1(u(1,0))^*
		\left[A(1,0)q_s(1,0)\right]
		\right)
		\notag\\
		&\quad+
		g_{u(1,1)}^{S^2}\left(
		h(1,1),
		\dd F_1(u(1,1))^*
		\left[A(1,1)q_s(1,1)\right]
		\right).
	\end{align}
	Combining equation \eqref{eq:differential1+2} with equation \eqref{eq:differential3+4} yields the desired result.
\end{proof}

\subsection{Gradient for admissible paths}
\label{subsec:gradient}

In order to define a gradient for the energy functional, we first have to choose an inner product on the space of admissible variations. A natural choice is the $L^2$-metric
\begin{align}
	\label{eq:l2-metric}
	G_u^0(h,k)
	=
	\int_0^1\int_0^1
	g_{u(s,t)}^{S^2}(h(s,t),k(s,t))
	\dd t\dd s,
	\qquad h,k\in T_u\mathcal{A}.
\end{align}
For path-straightening methods, however, the use of stronger Sobolev-type metrics in the path parameter $s$ is well established; see, for example, \cite{Klassen2006,Joshi2007}. In our setting, the differential of $E$ given in Proposition \ref{prop:first-variation} additionally involves boundary terms in the curve parameter $t$, motivating the use of Sobolev-type smoothing in this direction as well. We therefore consider the inner product
\begin{align}
	\label{eq:sobolev-path-metric}
	G_u^{\alpha_s,\alpha_t}(h,k)
	=
	\int_0^1\int_0^1
	g_{u(s,t)}^{S^2}(h,k)
	+
	\alpha_s g_{u(s,t)}^{S^2}(\nabla_s h,\nabla_s k)
	+
	\alpha_t g_{u(s,t)}^{S^2}(\nabla_t h,\nabla_t k)
	\dd t\dd s,
\end{align}
where $\alpha_s,\alpha_t\geq 0$ and $\nabla_s$ resp. $\nabla_t$ denote the covariant derivatives along $u$ induced by the Levi-Civita-connection on $S^2$ in $s-$ resp. $t-$direction.

We recall that the classical $H^1$-norm on
$H^1([0,1]^2,\R^3)$ is given by
\begin{align*}
	\norm{h}_{H^1}^2
	=
	\int_0^1\int_0^1
	|h|^2+|h_s|^2+|h_t|^2
	\dd t\dd s
\end{align*}
and the $L^2$-norm is given by
\begin{align*}
	\norm{h}_{L^2}^2
	=
	\int_0^1\int_0^1
	|h|^2
	\dd t\dd s.
\end{align*}

\begin{corollary}[Optimization problem 1]
	\label{cor:problem1}
	Let $\alpha_s,\alpha_t>0$ and
	$u\in\mathcal A_{u_0,u_1}$.
	Then there exists a unique weak Sobolev gradient
	\begin{align*}
	f\in V_u^1
	\coloneqq
	\left\{
	h\in H^1([0,1]^2,u^*TS^2):
	h(0,\cdot)=h(1,\cdot)=0
	\right\}
	\end{align*}
	satisfying
	\begin{align}
		\label{eq:weak-form}
	G^{\alpha_s,\alpha_t}_u(f,h)
	=\dd E(u)[h]
	\qquad\text{for all }h\in V_u^1.
	\end{align}
	Moreover, $f$ is the weak solution of the mixed
	Dirichlet-Neumann boundary value problem
	\begin{align*}
		(\operatorname{id}
		-\alpha_s\nabla_s^2
		-\alpha_t\nabla_t^2)f(s,t)
		&=
		\dd F_s^*(u(s,t))
		\left[\partial_t\big(A(s,t)q_{ss}(s,t)\big)\right],
		\\
		f(0,t)&=f(1,t)=0,
		\\
		\alpha_t\nabla_t f(s,1)
		&=
		-\dd F_s^*(u(s,1))
		\left[A(s,1)q_{ss}(s,1)\right],
		\\
		\alpha_t\nabla_t f(s,0)
		&=
		-\dd F_s^*(u(s,0))
		\left[A(s,0)q_{ss}(s,0)
		-\lambda c_{ss}(s,0)
		\right].
	\end{align*}
\end{corollary}

\begin{proof}
	Let $u\in\mathcal{A}_{u_0,u_1}$. The space $V_u^1$ is a closed subspace of the Hilbert space $H^1\left([0,1]^2,\R^3\right)$. To see this, notice that the projection
	\begin{align*}
		p_u\colon \left\{ h\in H^1\left([0,1]^2,\R^3\right)\mid h(0,\cdot)=h(1,\cdot)=0\right\}&\to H^1\left([0,1]^2\right),\\
		h&\mapsto p_u(h)(s,t)=\inner{h(s,t)}{u(s,t)}
	\end{align*}
	is continuous (since $u$ is smooth) and we have $V_u^1=p_u^{-1}\left(\left\{0\right\}\right)$. Notice that the domain of $p_u$ is also a closed subspace of $H^1\left([0,1]^2,\R^3\right)$.
	
	The bilinear form $G_u^{\alpha_s,\alpha_t}$ is continuous on $V_u^1\times V_u^1$ since for all $h,k\in V_u^1$ we have
	\begin{align*}
		\left|G_u^{\alpha_s,\alpha_t}(h,k)\right|&=\left|\int_0^1\int_0^1
		g^{S^2}(h,k)
		+
		\alpha_s g^{S^2}(\nabla_s h,\nabla_s k)
		+
		\alpha_t g^{S^2}(\nabla_t h,\nabla_t k)
		\dd t\dd s\right|\\
		&\leq
		\norm{h}_{L^2}\norm{k}_{L^2} + \alpha_s\norm{\nabla_s h}_{L^2}\norm{\nabla_s k}_{L^2} + \alpha_t\norm{\nabla_t h}_{L^2}\norm{\nabla_t k}_{L^2} \\
		&\leq 
		\norm{h}_{L^2}\norm{k}_{L^2} + \alpha_s\norm{h_s}_{L^2}\norm{k_s}_{L^2} + \alpha_t\norm{h_t}_{L^2}\norm{k_t}_{L^2}\\
		&\leq 
		\norm{h}_{H^1}\norm{k}_{H^1} + \alpha_s\norm{h}_{H^1}\norm{k}_{H^1} + \alpha_t\norm{h}_{H^1}\norm{k}_{H^1}\\
		&=
		(1+\alpha_s+\alpha_t)\norm{h}_{H^1}\norm{k}_{H^1}
	\end{align*}
	The first inequality is given by Cauchy-Schwarz, the other two are trivial by the definition of the covariant derivative and the $H^1$-norm.
	
	The bilinear form $G_u^{\alpha_s,\alpha_t}$ is coercive by equivalence of the covariant and classical $H^1$-norms.
	To justify the equivalence, we follow the argument
	of \cite[Lemma 2.3]{BauerMaorMichor2023}.
	Since we have the special case of paths of curves in $S^2$ we have for $h\in V_u^1$ that $\inner{h}{u}=0$ and therefore
	\begin{align*}
		h_s &= \nabla_s h-\inner{h}{u_s}u,\\
		h_t &= \nabla_t h-\inner{h}{u_t}u.
	\end{align*}
	Consequently,
	\begin{align*}
		|h_s|^2
		&=|\nabla_s h|^2+\inner{h}{u_s}^2\leq |\nabla_s h|^2 + \left|h\right|^2\left|u_s\right|^2,\\
		|h_t|^2
		&=|\nabla_t h|^2 + \inner{h}{u_t}^2 \leq|\nabla_t h|^2+ |h|^2|u_t|^2.
	\end{align*}
	As $u$ is smooth on the compact domain $[0,1]^2$,
	its first derivatives are uniformly bounded by a constant $C_u$. It follows that
	\begin{align*}
		\int_0^1\int_0^1 |h|^2 + |h_s|^2+|h_t|^2 \dd t \dd s \leq \left(1+2C_u^2\right) \int_0^1\int_0^1 |h|^2 + |\nabla_s h|^2+|\nabla_t h|^2 \dd t\dd s
	\end{align*}
	and we obtain
	\begin{align*}
		G_u^{\alpha_s,\alpha_t}(h,h)
		&\geq
		\min\{1,\alpha_s,\alpha_t\}
		\int_0^1\int_0^1
		|h|^2+|\nabla_s h|^2+|\nabla_t h|^2
		\dd t\dd s\\
		&\geq
		\frac{\min\{1,\alpha_s,\alpha_t\}}{1+2C_u^2}
		\int_0^1\int_0^1
		|h|^2+|h_s|^2+|h_t|^2
		\dd t\dd s\\
		&=
		C\norm{h}_{H^1}^2,
	\end{align*}
	where $C>0$ is independent of $h$.
	
	Moreover, $\dd E(u)$ is linear and bounded on $V_u^1$
	by the Cauchy-Schwarz inequality, the trace theorem,
	and the smoothness of the coefficients in
	Proposition \ref{prop:first-variation}.
	Hence, the Lax-Milgram lemma yields a unique
	$f\in V_u^1$ satisfying \eqref{eq:weak-form}.
	
	Thanks to the restriction to $V_u^1$, the $s$-boundary terms in the differential of Proposition~\ref{prop:first-variation} vanish and the differential of $E$ is given for $h\in V_u^1$ by
	\begin{align*}
		\dd E(u)[h]
		&=
		\int_0^1\int_0^1
		g_{u(s,t)}^{S^2}\left(
		h(s,t),
		\dd F_s^*(u(s,t))
		\left[
		\partial_t\left(A(s,t)q_{ss}(s,t)\right)
		\right]
		\right)
		\dd t\,\dd s
		\notag\\
		&\quad+
		\int_0^1
		g_{u(s,0)}^{S^2}\left(
		h(s,0),
		\dd F_s^*(u(s,0))
		\left[
		A(s,0)q_{ss}(s,0)
		-\lambda c_{ss}(s,0)
		\right]
		\right)
		\dd s
		\notag\\
		&\quad-
		\int_0^1
		g_{u(s,1)}^{S^2}\left(
		h(s,1),
		\dd F_s^*(u(s,1))
		\left[
		A(s,1)q_{ss}(s,1)
		\right]
		\right)
		\dd s
	\end{align*}
	Moreover, with integration by parts, we can rewrite the metric $G^{\alpha_s,\alpha_t}$ for $f,h\in T\mathcal{A}_{u_0,u_1}$ as
	\begin{align*}
		G^{\alpha_s,\alpha_t}(f,h)
		&=\int_0^1\int_0^1 g_{u(s,t)}^{S^2}(f,h) + \alpha_s g_{u(s,t)}^{S^2}(\nabla_s f,\nabla_s h) + \alpha_t g_{u(s,t)}^{S^2}(\nabla_t f,\nabla_t h) \dd t \dd s\\
		&= \int_0^1\int_0^1
		g^{S^2}\left(\left(
		f-\alpha_s\nabla_s^2f-\alpha_t\nabla_t^2f\right)(s,t),
		h(s,t)
		\right)
		\dd t\,\dd s
		\\
		&\quad+
		\alpha_t\int_0^1
		g^{S^2}(\nabla_t f(s,1),h(s,1))
		\dd s
		\\
		&\quad-
		\alpha_t\int_0^1
		g^{S^2}(\nabla_t f(s,0),h(s,0))
		\dd s.
	\end{align*}
	Comparing these terms with the expression for $\dd E(u)[h]$ yields the stated equations.
\end{proof}

For the second optimization problem \eqref{eq:initial-minimization}, admissible paths are constant with respect to the deformation parameter $s$. Hence tangent vectors are constant in the $s$-direction as well. In this case, smoothing in the $s$-direction is not required, and we set $\alpha_s=0$.

\begin{corollary}[Optimization problem 2]
	\label{cor:problem2}
	Let $\alpha_t>0$ and $\alpha_s=0$, and let
	$u\in\mathcal{A}_{\mathrm{const}}$.
	Then there exists a unique weak Sobolev gradient
	\begin{align*}
		f\in V_u^2
		\coloneqq H^1([0,1],u^*TS^2)
	\end{align*}
	satisfying
	\begin{align*}
		G^{0,\alpha_t}_u(f,h)
		=\dd E(u)[h]
		\qquad
		\text{for all }h\in V_u^2.
	\end{align*}
	Moreover, $f$ is the weak solution of the
	Neumann boundary value problem
	\begin{align*}
		(\operatorname{id}-\alpha_t\nabla_t^2)f(t)
		&=
		\int_0^1
		\dd F_s^*(u(t))
		\left[\partial_t\big(A(s,t)q_{ss}(s,t)\big)\right]
		\dd s
		\\
		&\quad-
		\left[
		\dd F_s^*(u(t))
		\left[\partial_t\big(A(s,t)q_s(s,t)\big)
		\right]\right]_{s=0}^{s=1},
		\qquad t\in(0,1),
		\\
		\alpha_t\nabla_t f(0)
		&=
		-\int_0^1
		\dd F_s^*(u(0))
		\left[
		A(s,0)q_{ss}(s,0)
		-\lambda c_{ss}(s,0)
		\right]
		\dd s
		\\
		&\quad-
		\left[
		\dd F_s^*(u(0))
		\left[
		\lambda c_s(s,0)-A(s,0)q_s(s,0)
		\right]
		\right]_{s=0}^{s=1},
		\\
		\alpha_t\nabla_t f(1)
		&=
		-\int_0^1
		\dd F_s^*(u(1))
		\left[A(s,1)q_{ss}(s,1)\right]
		\dd s
		\\
		&\quad+
		\left[
		\dd F_s^*(u(1))
		\left[A(s,1)q_s(s,1)\right]
		\right]_{s=0}^{s=1}.
	\end{align*}
\end{corollary}

\begin{proof}
	Since $u\in\mathcal{A}_{\mathrm{const}}$,
	admissible variations are independent of $s$.
	Hence, the Sobolev metric reduces to
	\begin{align*}
		G^{0,\alpha_t}_u(f,h)
		=
		\int_0^1
		g^{S^2}(f,h)
		+
		\alpha_t g^{S^2}(\nabla_t f,\nabla_t h)
		\dd t,\quad f,h\in V_u^2.
	\end{align*}
	As in Problem 1, this defines a continuous
	and coercive bilinear form on the Hilbert
	space $V_u^2$.
	Since $\dd E(u)$ is a continuous linear
	functional on this space, the Lax--Milgram
	theorem yields a unique weak Sobolev gradient $f\in V_u^2$.
	
	Since both the admissible paths and their variations are independent
	of $s$, we can rearrange the terms in \eqref{eq:first-variation-general}
	by integrating the bulk terms with respect to $s$, combining them
	with the boundary terms at $s=0$ and $s=1$, and collecting the
	remaining boundary and corner terms at $t=0$ and $t=1$.
	Comparing the resulting expression with the integration-by-parts
	formula for $G_u^{0,\alpha_t}(f,h)$ yields the stated Neumann
	boundary value problem.
	
\end{proof}

\section{Path-straightening algorithm and numerical results}
\label{sec:algorithm}

Path-straightening methods in the elastic framework are well established for Euclidean curve shape analysis; see, for example,
\cite{Joshi2007,Srivastava2011}. In the Euclidean setting, the
SRVT allows to work directly in the space of SRVT representations: after optimizing a path $s\mapsto q(s,\cdot)$, the corresponding Euclidean curve path $s\mapsto c(s,\cdot)$ can be reconstructed by the inverse SRVT given in \eqref{eq:inverse-srvt}, up to the choice of a basepoint. This direct approach is not available in
the prescribed-deformation setting as an arbitrary update in $q$-space will generally reconstruct a Euclidean curve path which does not satisfy the
constraint $c(s,t)=F_s(u(s,t))$ for $u(s,t)\in S^2$, where $F$ is as in \eqref{eq:F}. Remember that a path of curves constrained to the deforming surfaces is represented by a smooth map $u(s,t)\in S^2$ with $u_t(s,t)\neq 0$ via the identification $c(s,t)=F_s(u(s,t))$.
	
For the numerical method presented in this section, it is more convenient to optimize a discrete version of the energy given in Subsection \ref{subsec:constrained-energy}. 
Thus, Subsection \ref{subsec:discrete-energy} defines the discrete energy functional. In Subsection \ref{subsec:discrete-gradients} the gradients motivated by \ref{subsec:gradient} are derived in the discrete setting.
The resulting algorithm can be understood as a constrained path-straightening algorithm and is formulated in \ref{subsec:algorithm}.

\subsection{Discrete energy}
\label{subsec:discrete-energy}
Let $m,n\in \mathbb{N}$.
For $i\in\{0,\ldots,n\}$ and $j\in\{0,\ldots,m\}$ we represent a path of curves $u(s,t)$ on $S^2$ by
\begin{align}
	\label{eq:discrete-pushed-curve}
	u_{i,j}
	\coloneqq
	u(s_i,t_j)
	=
	u\left(\frac{i}{n},\frac{j}{m}\right),
	\qquad
	c_{i,j}
	\coloneqq
	F_{s_i}(u_{i,j}),
\end{align}
where $s_i=i\Delta s$, $t_j=j\Delta t$, $\Delta s=1/n$ and $\Delta t=1/m$.

We approximate derivatives in the curve direction by forward differences. We set
\begin{align}
	\label{eq:Dtc}
	\left(D_t c\right)_{i,j}
	\coloneqq
	\frac{c_{i,j+1}-c_{i,j}}{\Delta t},\quad i=0,\ldots,n,\quad j=0,\ldots,m-1.
\end{align}
The corresponding discrete square-root velocity transform is defined by
\begin{align*}
	q_{i,j}
	\coloneqq
	\frac{\left(D_t c\right)_{i,j}}{\sqrt{|\left(D_t c\right)_{i,j}|}},
	\qquad
	i=0,\ldots,n,\quad j=0,\ldots m-1.
\end{align*}
Since the curves are assumed to be immersed, for a sufficiently fine discretization the denominator is non-zero for all $s_i$ and $t_j$.
In the following, we use the notation
\begin{align*}
	u=\left(u_{i,j}\right),\qquad
	c=\left(c_{i,j}\right),\qquad
	q=\left(q_{i,j}\right)
\end{align*}
for the discrete quantities introduced in this subsection. Whenever it is clear from the context, we use the same notation for other array-valued quantities.

The derivative in the path direction is approximated by
\begin{align}
	\label{eq:Dsq}
	\left(D_s q\right)_{i,j}
	\coloneqq
	\frac{q_{i+1,j}-q_{i,j}}{\Delta s},
	\qquad
	i=0,\ldots,n-1,\quad j=0,\ldots m-1.
\end{align}
Similarly, the basepoint velocity is approximated by
\begin{align*}
	\left(D_s c\right)_{i,0}
	\coloneqq
	\frac{c_{i+1,0}-c_{i,0}}{\Delta s},\quad i=0,\ldots, n-1.
\end{align*}
This yields the discrete deformation-constrained elastic energy
\begin{align}
	\label{eq:discrete-energy}
	E_{n,m}(u)
	=
	\frac{\lambda }{2}
	\sum_{i=0}^{n-1}
	|\left(D_s c\right)_{i,0}|^2\,\Delta s
	+
	\frac12
	\sum_{i=0}^{n-1}\sum_{j=0}^{m-1}
	|\left(D_s q\right)_{i,j}|^2\,\Delta t\,\Delta s.
\end{align}
The first term in \eqref{eq:discrete-energy} measures the motion of the basepoint and is denoted by $E_{n,m,\mathrm{base}}$, while the second term measures the elastic deformation of the curve in SRVT coordinates and is denoted by $E_{n,m,\mathrm{elastic}}$.  The optimization variables are the points $u_{i,j}\in S^2$, and the surface deformation enters through the map $F_{s_i}$.

We discretize the horizontal defect $H(q)$ defined in \eqref{eq:horizontal-defect}. We set
\begin{align*}
	\left(D_t q\right)_{i,j}
	&\coloneqq
	\frac{q_{i,j+1}-q_{i,j}}{\Delta t},\quad i=0,\ldots,n,\quad j=0,\ldots, m-2,\\
	\left(D_t\inner{D_s q}{q}\right)_{i,j}
	&\coloneqq
	\frac{
		\inner{\left(D_s q\right)_{i,j+1}}{q_{i,j+1}}
		-
		\inner{\left(D_s q\right)_{i,j}}{q_{i,j}}
	}{\Delta t},\quad i=0,\ldots,n-1,\quad j=0,\ldots, m-2.
\end{align*}
Then, we define
\begin{align}
	\label{eq:discrete-horizontal-defect}
	H_{i,j}
	\coloneqq
	\inner{\left(D_s q\right)_{i,j}}{\left(D_t q\right)_{i,j}}
	-
	\frac12 \left(D_t\inner{D_s q}{q}\right)_{i,j}.
\end{align}
The horizontal defect at the deformation parameter $s_i$ is then given by
\begin{align*}
	H_i\coloneqq \sqrt{\sum_{j=0}^{m-2} \left(H_{i,j}\right)^2\Delta t}.
\end{align*}

\subsection{Discrete gradients}
\label{subsec:discrete-gradients}
Analogous to the continuous setting in
Subsection~\ref{subsec:gradient}, we consider different
Riemannian metrics to define gradients of the discrete
energy functional. The construction of discrete Sobolev
metrics on spaces of curves has recently been studied
in \cite{cerqueira2025sobolev}.
In our setting, we construct a discrete covariant
Sobolev-type metric on the product sphere by
approximating the covariant derivatives in both
the deformation and the curve direction.

We start by deriving the gradient for the standard inner product given for $u\in \left(S^2\right)^{(n+1)(m+1)}$ and $h,k\in T_u\left(S^2\right)^{(n+1)(m+1)}$ by
\begin{align}
	\label{eq:standard_inner_product}
	g_{n,m,u}^{S^2}(h,k)=\sum_{i=0}^{n}\sum_{j=0}^{m}g^{S^2}(h_{i,j},k_{i,j})=\sum_{i=0}^{n}\sum_{j=0}^{m}\inner{h_{i,j}}{k_{i,j}}.
\end{align}
Note that the second equality holds with the standard identification $TS^2\subset T\R^3\big|_{S^2}$.
The energy functional is defined in \eqref{eq:discrete-energy} for $u\in\left(S^2\right)^{(n+1)\cdot (m+1)}$ by
\begin{align*}
E_{n,m}(u)	=
	\frac{\lambda }{2}
	\sum_{i=0}^{n-1}
	|\left(D_s c\right)_{i,0}|^2\,\Delta s
	+
	\frac12
	\sum_{i=0}^{n-1}\sum_{j=0}^{m-1}
	|\left(D_s q\right)_{i,j}|^2\,\Delta t\,\Delta s.
\end{align*}
By a slight abuse of notation, we use $E_{n,m}$ also for the energy expressed in
terms of the discrete curve points $c$ or their SRVT representations $q$.
It depends through the composition
\begin{align*}
	u\mapsto c\mapsto D_t c\mapsto q,
\end{align*}
where all the discrete quantities are defined in the previous subsection.
Thus, the gradient is obtained by pulling back variations through these maps.
We first consider the elastic part as a function of the discrete SRVT variables
$q$. For
\begin{align}
	E_{n,m,\mathrm{elastic}}(q)
	\coloneqq
	\frac12
	\sum_{i=0}^{n-1}\sum_{j=0}^{m-1}
	|\left(D_s q\right)_{i,j}|^2\,\Delta s\,\Delta t,
\end{align}
where $D_s q$ is defined in \eqref{eq:Dsq}, the gradient with respect to the standard inner product \ref{eq:standard_inner_product} on the discrete arrays is
\begin{align}
	\label{Grad1}
	\nabla_{q_{0,j}}E_{n,m,\mathrm{elastic}}(q) 
	&=
	\frac{\Delta t}{\Delta s}\left(q_{0,j}-q_{1,j}\right),
	&&j=0,\ldots,m-1,\\
	\nabla_{q_{i,j}}E_{n,m,\mathrm{elastic}}(q)
	&=
	\frac{\Delta t}{\Delta s}\left(2q_{i,j}-q_{i-1,j}-q_{i+1,j}\right),
	&&i=1,\ldots,n-1,\ j=0,\ldots,m-1,\\
	\nabla_{q_{n,j}}E_{n,m,\mathrm{elastic}}(q) 
	&=
	\frac{\Delta t}{\Delta s}\left(q_{n,j}-q_{n-1,j}\right),
	&&j=0,\ldots, m-1.
\end{align}
For variations $\zeta$ of $q$ we have
\begin{align*}
	\dd E_{n,m,\mathrm{elastic}}(q)[\zeta]
	=
	\sum_{i=0}^{n}\sum_{j=0}^{m-1}
	\inner{\zeta_{i,j}}{\nabla_{q_{i,j}}E_{n,m,\mathrm{elastic}}(q)}.
\end{align*}
In the constrained problem \eqref{eq:discrete-pushed-curve} the variables $q_{i,j}$
are obtained from curve points satisfying $c_{i,j}=F_{s_i}(u_{i,j})$. Hence
an admissible variation of $q$ has to be induced by a variation
$\eta$ of the curve points $c$. The discretization of
\eqref{eq:dRc} gives
\begin{align*}
	\zeta_{i,j}
	=
	\left(A_cD_t\eta\right)_{i,j},\quad i=0,\ldots n,\quad j=0,\ldots m-1,
\end{align*}
where
\begin{align*}
	\left(A_cD_t\eta\right)_{i,j}
	=
	\frac{\left(D_t\eta\right)_{i,j}}{\sqrt{|\left(D_t c\right)_{i,j}|}}
	-
	\frac{\left(D_t c\right)_{i,j}}{2|\left(D_t c\right)_{i,j}|^{5/2}}
	\inner{\left(D_t c\right)_{i,j}}{\left(D_t\eta\right)_{i,j}}.
\end{align*}
Using Lemma~\ref{lem:Ac-self-adjoint}, we obtain
\begin{align*}
	\inner{\zeta_{i,j}}{\nabla_{q_{i,j}}E_{n,m,\mathrm{elastic}}}
	&=
	\inner{\left(A_{c}D_t\eta\right)_{i,j}}
	{\nabla_{q_{i,j}}E_{n,m,\mathrm{elastic}}} 
	=
	\inner{\left(D_t\eta\right)_{i,j}}
	{A_{c}\nabla_{q_{i,j}}E_{n,m,\mathrm{elastic}}}.
\end{align*}
We define $p$ by
\begin{align}
	\label{Grad2}
	p_{i,j}
	\coloneqq
	A_c\nabla_{q_{i,j}}E_{n,m,\mathrm{elastic}}.
\end{align}
It remains to pull the gradient \eqref{Grad2} back to the curve points $c$. This is
done by the discrete adjoint $D_t^*$, for example the array that satisfies
\begin{align*}
	\sum_{i=0}^{n}\sum_{j=0}^{m-1}
	\inner{D_t\eta_{i,j}}{p_{i,j}}
	=
	\sum_{i=0}^{n}\sum_{j=0}^{m}
	\inner{\eta_{i,j}}{\left(D_t^*p\right)_{i,j}}.
\end{align*} 
It is given by 
\begin{align*}
	(D_t^*p)_{i,j}
	=
	\begin{cases}
		-\frac{1}{\Delta t}p_{i,0},
		& j=0,	\, i=0,\ldots,n,\\
		\frac{1}{\Delta t}(p_{i,j-1}-p_{i,j}),
		& j=1,\ldots,m-1,	\, i=0,\ldots,n.\\
		\frac{1}{\Delta t}p_{i,m-1},	
		& j=m,	\, i=0,\ldots,n.
	\end{cases}
\end{align*}
Therefore, the discrete gradient of the elastic part with respect to the curve
points is
\begin{align*}
	\nabla_{c_{i,j}} E_{n,m,\mathrm{elastic}}(c)
	=
	(D_t^*p)_{i,j},\quad i=0,\ldots,n,\:j=0,\ldots,m.
\end{align*}

For the basepoint term
\begin{align*}
	E_{n,m,\mathrm{base}}(c)
	=
	\frac{\lambda }{2}
	\sum_{i=0}^{n-1}
	|D_s c_{i,0}|^2\,\Delta s
\end{align*}
we directly get the gradient
\begin{align*}
	\nabla_{c_{0,0}} E_{n,m,\mathrm{base}}(c)
	&=
	\frac{\lambda }{\Delta s}
	\left(
	c_{0,0}-c_{1,0}
	\right),\\
	\nabla_{c_{i,0}} E_{n,m,\mathrm{base}}(c)
	&=
	\frac{\lambda }{\Delta s}
	\left(
	2c_{i,0}-c_{i-1,0}-c_{i+1,0}
	\right),
	\qquad
	i=1,\ldots,n-1,\\
	\nabla_{c_{n,0}} E_{n,m,\mathrm{base}}(c)
	&=
	\frac{\lambda }{\Delta s}
	\left(
	c_{n,0}-c_{n-1,0}
	\right).
\end{align*}
Thus, the full discrete gradient with respect to the curve points is
\begin{align}
	\label{eq:discrete-c-gradient}
	\nabla_{c_{i,j}} E_{n,m}(c)
	=
	\begin{cases}
		(D_t^*p)_{0,0}
		+
		\frac{\lambda }{\Delta s}
		\left(
		c_{0,0}-c_{1,0}
		\right),
		& i=0,\:j=0,\\
		(D_t^*p)_{i,0}
		+
		\frac{\lambda }{\Delta s}
		\left(
		2c_{i,0}-c_{i-1,0}-c_{i+1,0}
		\right),
		& i=1,\ldots, n-1,\:j=0,\\
		(D_t^*p)_{n,0}
		+
		\frac{\lambda }{\Delta s}
		\left(
		c_{n,0}-c_{n-1,0}
		\right),
		& i=n,\:j=0,\\
		(D_t^*p)_{i,j},
		& i=0,\ldots, n,\:j=1,\ldots,m.
	\end{cases}
\end{align}
Finally, we pull the gradient back to the reference variable $u$. A
tangent vector $h\in T_{u}\left(S^2\right)^{(n+1)\cdot(m+1)}$ induces a variation of $c$ given by
\begin{align*}
	\eta_{i,j}
	=
	\dd F_{s_i}(u_{i,j})[h_{i,j}],\quad i=0,\ldots,n,\:j=0,\ldots, m.
\end{align*}
Using the definition of the adjoint in \eqref{eq:adjoint}, we obtain
\begin{align*}
	\inner{\eta_{i,j}}{\nabla_{c_{i,j}}E_{n,m}(c)}
	=
	g_{u_{i,j}}^{S^2}
	\left(
	h_{i,j},
	\dd F_{s_i}^*(u_{i,j})
	\left(
	\nabla_{c_{i,j}}E_{n,m}(c)
	\right)
	\right),\quad i=0,\ldots,n,\:j=0,\ldots, m.
\end{align*}
The gradient with respect to $u$ is therefore given by
\begin{align}
	\label{eq:discrete-gradient}
	\nabla_{u_{i,j}}E_{n,m}(u)
	=
	\dd F_{s_i}^*(u_{i,j})
	\left(
	\nabla_{c_{i,j}}E_{n,m}(c)
	\right),
	\qquad
	i=0,\ldots,n,\quad j=0,\ldots,m,
\end{align}
where $\nabla_{c_{i,j}}E_{n,m}(c)$ is given in \eqref{eq:discrete-c-gradient}.

Using the trivial identification $TS^2\subset T\R^3\big|_{S^2}$,
the discretized version of the $L^2$-metric given in  \eqref{eq:l2-metric} given for $u\in \left(S^2\right)^{(n+1)(m+1)}$ and $h,k\in T_u\left(S^2\right)^{(n+1)(m+1)}$ by
\begin{align*}
	G_{n,m,u}^{L^2}(h,k)
	=
	\sum_{i=0}^{n}\sum_{j=0}^{m}
	w_i^s w_j^t \inner{h_{i,j}}{k_{i,j}}\Delta t \Delta s,
\end{align*} 
where $w^s$ and $w^t$ are the trapezoidal weights, e.g. 
\begin{align*}
	&w_0^s=w_n^s=\frac{1}{2},\quad w_i^s=1,\quad i=1,\ldots,n-1,\\
	&w_0^t=w_m^t=\frac{1}{2},\quad w_j^t=1,\quad j=1,\ldots,m-1.
\end{align*}
We obtain the equality
\begin{align*}
	G_{n,m,u}^{L^2}(h,k)=\inner{Wh}{k}
\end{align*}
where
\begin{align*}
	W\colon \R^{3\cdot (n+1)\cdot (m+1)}\to \R^{3\cdot (n+1)\cdot (m+1)},\:\left(Wa\right)_{i,j}=\Delta s \Delta t w_i^sw_j^t a_{i,j}.
\end{align*}
Therefore we obtain the corresponding $L^2$-gradient by
\begin{align*}
	\left(\nabla^{L^2}E_{n,m}(u)\right)_{i,j} = \frac{1}{\Delta s \Delta t\cdot w_i^sw_j^t}\nabla_{u_{i,j}}E_{n,m}(u),\quad i=0,\ldots,n,\:j=0,\ldots, m.
\end{align*}
 We choose the discrete version of the Sobolev-type metric given in \ref{eq:sobolev-path-metric} to be
\begin{equation}
	\label{eq:discrete-sobolev-metric}
	\begin{split}
	G_{n,m,u}^{\alpha_s,\alpha_t}(h,k)
	=
	&\sum_{i=0}^{n}\sum_{j=0}^{m}
	w_i^s w_j^t \inner{h_{i,j}}{k_{i,j}}\Delta t \Delta s\\
	+
	&\sum_{i=0}^{n-1}\sum_{j=0}^{m}\alpha_sw_j^t\inner{\left(\tilde{D}_s(u)h\right)_{i,j}}{\left(\tilde{D}_s(u)k\right)_{i,j}}\Delta t \Delta s\\
	+
	&\sum_{i=0}^{n}\sum_{j=0}^{m-1}
	\alpha_tw_i^s\inner{\left(\tilde{D}_t(u)h\right)_{i,j}}{\left(\tilde{D}_t(u)k\right)_{i,j}}
	\Delta t \Delta s,
	\end{split}
\end{equation} 
where
\begin{align*}
	\tilde{D}_s(u)&\colon \R^{3\cdot(n+1)\cdot(m+1)}\to \R^{3\cdot n \cdot (m+1)},\: \left(\tilde{D}_s(u)h\right)_{i,j} =
	\left(D_sh\right)_{i,j} - \inner{\left(D_sh\right)_{i,j}}{u_{i,j}}u_{i,j},\\
	\tilde{D}_t(u)&\colon \R^{3\cdot(n+1)\cdot(m+1)}\to \R^{3\cdot (n+1) \cdot m},\:	\left(\tilde{D}_t(u)h\right)_{i,j} =
	\left(D_th\right)_{i,j} - \inner{\left(D_th\right)_{i,j}}{u_{i,j}}u_{i,j},
\end{align*}
which describe the discrete versions of the covariant derivatives $\nabla_s$ and $\nabla_t$ on $S^2$.
Using
 \begin{align*}
	&W_s\colon \R^{3\cdot n\cdot (m+1)}\to \R^{3\cdot n\cdot (m+1)},\:\left(W_sa\right)_{i,j}=\Delta s \Delta t w_j^t a_{i,j},\\
	&W_t\colon \R^{3\cdot (n+1)\cdot m}\to \R^{3\cdot (n+1)\cdot m},\:\left(W_ta\right)_{i,j}=\Delta s \Delta t w_i^s a_{i,j}.
\end{align*}
we equivalently have
\begin{align*}
	G_{n,m,u}^{\alpha_s,\alpha_t}(h,k)=\inner{Wh}{k} 
	+
	 \alpha_s\inner{W_s\tilde{D}_s(u)h}{\tilde{D}_s(u)k}
	+
	\alpha_t\inner{W_t\tilde{D}_t(u)h}{\tilde{D}_t(u)k}.
\end{align*}
Introducing the corresponding $S^2$-adjoints
\begin{align*}
	\tilde{D}_s(u)^*h &= \tilde{D}_s(u)^\top h - \inner{\tilde{D}_s(u)^\top h }{u}u,\\
	\tilde{D}_t(u)^*h &= \tilde{D}_t(u)^\top h - \inner{\tilde{D}_t(u)^\top h }{u}u,
\end{align*}
we obtain that
\begin{align*}
	G_{n,m,u}^{\alpha_s,\alpha_t}(h,k) = \inner{\left(W + \alpha_s\tilde{D}_s(u)^*W_s\tilde{D}_s(u) + \alpha_t\tilde{D}_t(u)^*W_t\tilde{D}_t(u)  \right)h}{k}.
\end{align*}
All in all, with
\begin{align*}
	P(u)\coloneq W + \alpha_s\tilde{D}_s(u)^*W_s\tilde{D}_s(u) + \alpha_t\tilde{D}_t(u)^*W_t\tilde{D}_t(u)
\end{align*}
the Sobolev-gradient satisfies
\begin{align}
	\label{eq:sobolev-gradient}
	P(u)\nabla^{\alpha_s,\alpha_t}E_{n,m}(u) = \nabla_uE_{n,m}(u).
\end{align}

\subsection{Path-straightening algorithm}
\label{subsec:algorithm}

We now specialize the discrete gradient derived in the previous
subsection to the two classes of problems considered in Subsection \ref{subsec:constrained-energy} and formulate the resulting path-straightening algorithm.
In both cases, we restrict the admissible tangent vectors to a linear subspace $V_u\subset T_u\left(S^2\right)^{(n+1)(m+1)}$ and the Sobolev-gradient is the unique element $g_u\in V_u$ satisfying
\begin{align}
	\label{eq:restricted-gradient}
	G_{n,m,u}^{\alpha_s,\alpha_t}\left(g_u,h\right) = \dd E(u)[h] \qquad \forall h\in V_u.
\end{align}
The gradient $\nabla^{\alpha_s,\alpha_t}E_{n,m}(u)$ derived in \eqref{eq:sobolev-gradient} above correspond to the choice\\ $V_u=T_u\left(S^2\right)^{(n+1)(m+1)}$. Notice that $T_u\left(S^2\right)^{(n+1)(m+1)}$ is preserved by $P(u)$ by construction.

\paragraph{Optimization problem 1: fixed $s$-boundary.}
Here the initial and final curve is prescribed, so
\begin{align*}
	V_{u,n,m}^1 = \left\{h\in T_u\left(S^2\right)^{(n+1)(m+1)} : h_{0,j}=h_{n,j}=0,\ j=0,\ldots,m\right\},
\end{align*}
i.e., $u_{0,j}$ and $u_{n,j}$ are fixed for all $j$ and only
$u_{i,j}$, $i=1,\ldots,n-1$, are optimization variables. We thus solve the Dirichlet-boundary problem
\begin{align}
	\label{eq:gradient1}
	\left(P(u)g_u^1\right)_{i,j} &=  \nabla_{u_{i,j}}E_{n,m}(u),
	\qquad
	i=1,\ldots,n-1,\quad j=0,\ldots,m,\\
	\left(g_u^1\right)_{0,j}&=\left(g_u^1\right)_{n,j}=0,\quad j=0,\ldots,m.
\end{align}

\paragraph{Optimization problem 2: optimization over the initial curve.}
Here we restrict to paths that are constant in $s$, so that $u$ can be represented by $u_j$ for $j=0,\ldots,m$ and 
\begin{align*}
V_{u,n,m}^2
=
\left\{
h\in T_u(S^2)^{(n+1)(m+1)}
:
h_{i,j}=h_{0,j}
\text{ for all } i,j
\right\}.
\end{align*}
We can chose $\alpha_s=0$ due to this restriction.
Introducing
\begin{align*}
	Q(u)
	&\coloneqq
	\tilde W
	+\alpha_t\tilde D_t(u)^*\tilde W_t\tilde D_t(u),
\end{align*}
where
\begin{align*}
	(\tilde W a)_j
	&=\Delta t\,w_j^t a_j,
	\quad j=0,\ldots,m,\\
	(\tilde W_t a)_j
	&=\Delta t\,a_j,
	\quad j=0,\ldots,m-1,
\end{align*}
we obtain
\begin{align}
	\label{eq:gradient2}
	Q(u)g_u^2
	=
	\left(\sum_{i=0}^{n}
	\nabla_{u_{i,j}}E_{n,m}(u)\right).
\end{align}

\paragraph{Algorithm to solve optimization problem 1 and 2.}
In order to solve optimization problem $k$, $k\in\left\{1,2\right\}$, we use the path straightening approach proposed in this paper.
The path straightening is performed via a Riemannian gradient descent method given in \cref{Alg}. For this purpose, we use the classical normalization
retraction on the product of spheres (cf.~\cite[Example 4.1.1]
{absil2008}) given by
\begin{align*}
	\mathcal{R}_u\colon T_u(S^2)^{(n+1)(m+1)}\to (S^2)^{(n+1)(m+1)},\quad \mathcal{R}_u(h)=\frac{u+h}{\left|u+h\right|}.
\end{align*}
Here, the normalization is understood pointwise.
By construction, the retraction preserves the fixed
endpoint curves in optimization problem 1 and the
independence of the deformation parameter $s$ in
optimization problem 2.
The induced norm by the discrete Sobolev metric given in \eqref{eq:discrete-sobolev-metric} is defined by
\begin{align*}
	\norm{\cdot}_{\alpha_s,\alpha_t}\coloneq\sqrt{G_{n,m,u}^{\alpha_s,\alpha_t}\left(\cdot,\cdot\right)}.
\end{align*}
The step size is chosen via Armijo-backtracking (see \cite{absil2008,armijo1966}). Starting from an initial step size $\tau_0$ and chosing $\sigma,\beta \in (0,1)$, at an iterate $u$ we reduce the step size to $\tau \leftarrow \beta \tau$ until the Armijo condition
\begin{align*}
	E_{n,m}(u)-E_{n,m}\left(\mathcal{R}_u\left(-\tau g_u^k\right)\right)\geq \sigma \tau \norm{g_u^k}_{\alpha_s,\alpha_t}^2
\end{align*}
is satisfied.
As a stopping criterium, we choose a threshold $\varepsilon>0$ and stop the algorithm if
\begin{align*}
	\norm{g_u^k}_{\alpha_s,\alpha_t}\coloneq\sqrt{G_{n,m,u}^{\alpha_s,\alpha_t}\left(g_u^k,g_u^k\right)}\leq \varepsilon.
\end{align*}

\begin{algorithm}
	\caption{Constrained path-straightening}
	\label{Alg}
	\begin{algorithmic}[1]
		\State \textbf{Input:} Surface deformation $F_s\colon S^2\to\R^3$, initial path $u\in(S^2)^{(n+1)(m+1)}$,
		problem class $k\in\{1,2\}$, basepoint weight $\lambda\geq0$,
		Sobolev parameters $\alpha_s,\alpha_t\geq0$,
		initial step size $\tau_0>0$, parameters $\beta,\sigma \in(0,1)$, tolerance $\varepsilon>0$
		\While{\textbf{true}}
		\State Compute $g_u^k$ using
		\eqref{eq:gradient1} or \eqref{eq:gradient2}
		\If{$\norm{g_u^k}_{\alpha_s,\alpha_t}\leq\varepsilon$}
		\State \textbf{break}
		\EndIf
		\State Choose $\tau$ by Armijo-backtracking line search
		\State $u\leftarrow \mathcal{R}_u\left(-\tau g_u^k\right)$
		\EndWhile
		\State \textbf{Output:} $u$
	\end{algorithmic}
\end{algorithm}

\subsection{Numerical results}
\label{subsec:numerical-results}

\paragraph{Optimization problem 1.}
We illustrate the discrete path-straightening algorithm on two synthetic surface deformations. 
First, we use the identity deformation, which keeps the sphere fixed:
\begin{align}
	\label{identity}
F_s=\operatorname{id}_{S^2},
\qquad s\in[0,1]
\end{align}
Second, for a width $w>0$ and a height $h>0$ we use a radial bump deformation centered at
$e_1=(1,0,0)\in S^2$. It is given by
\begin{align}
	\label{bump}
F_s(u)
=
r_{w,h}(s,u)u,
\qquad u=(x,y,z)\in S^2,
\end{align}
where
\begin{align*}
r_{w,h}(s,u)
=
1
+
h\sin^2(0.5\pi s)
\mathrm{e}^{
-\frac{(1-x)^2}{2w^2}}.
\end{align*}

\begin{figure}[ht]
	\centering
		\includegraphics[width=0.23\textwidth]{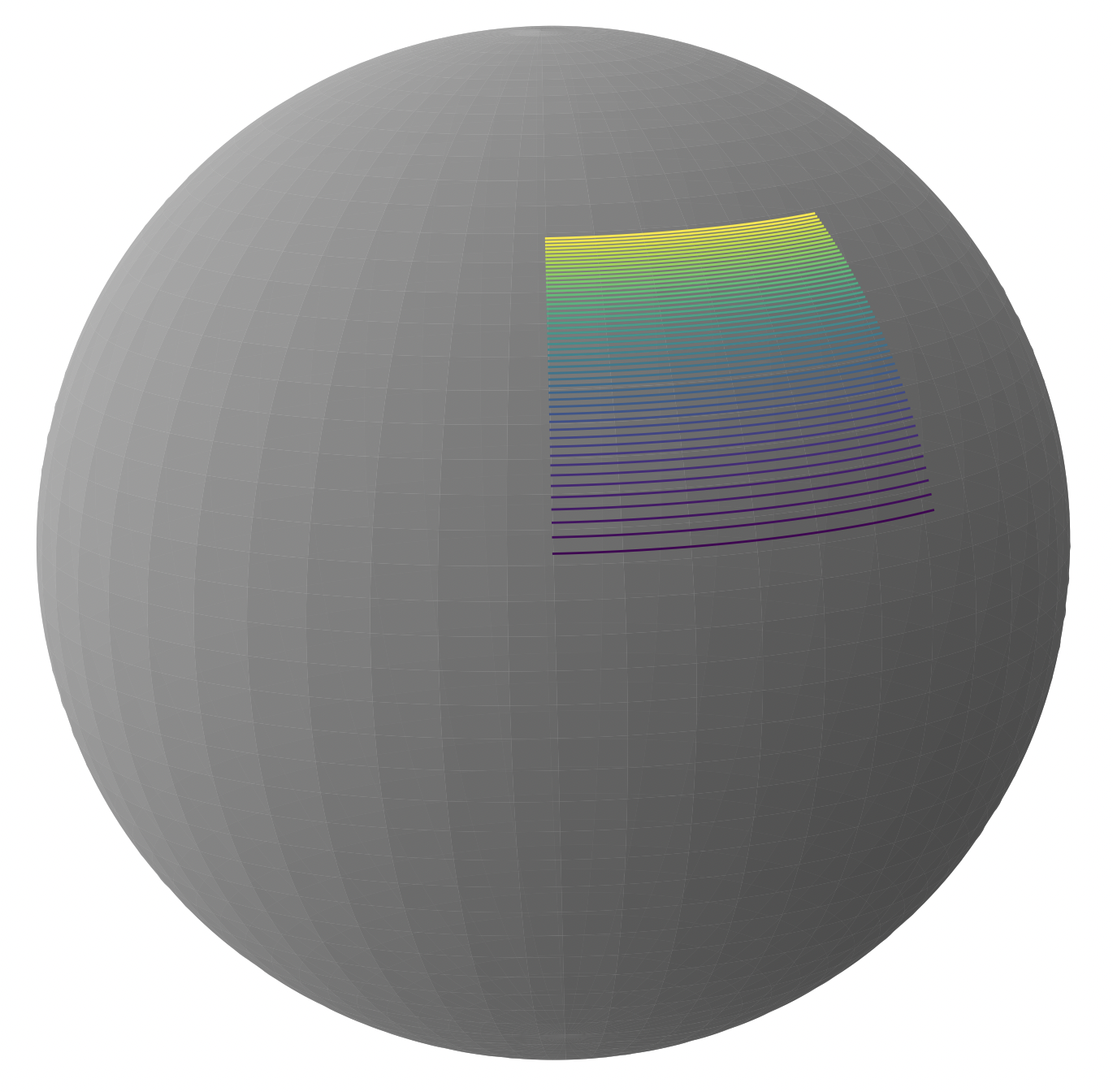} 
		\includegraphics[height=0.21\textwidth]{images/bar} 
		\includegraphics[width=0.35\textwidth]{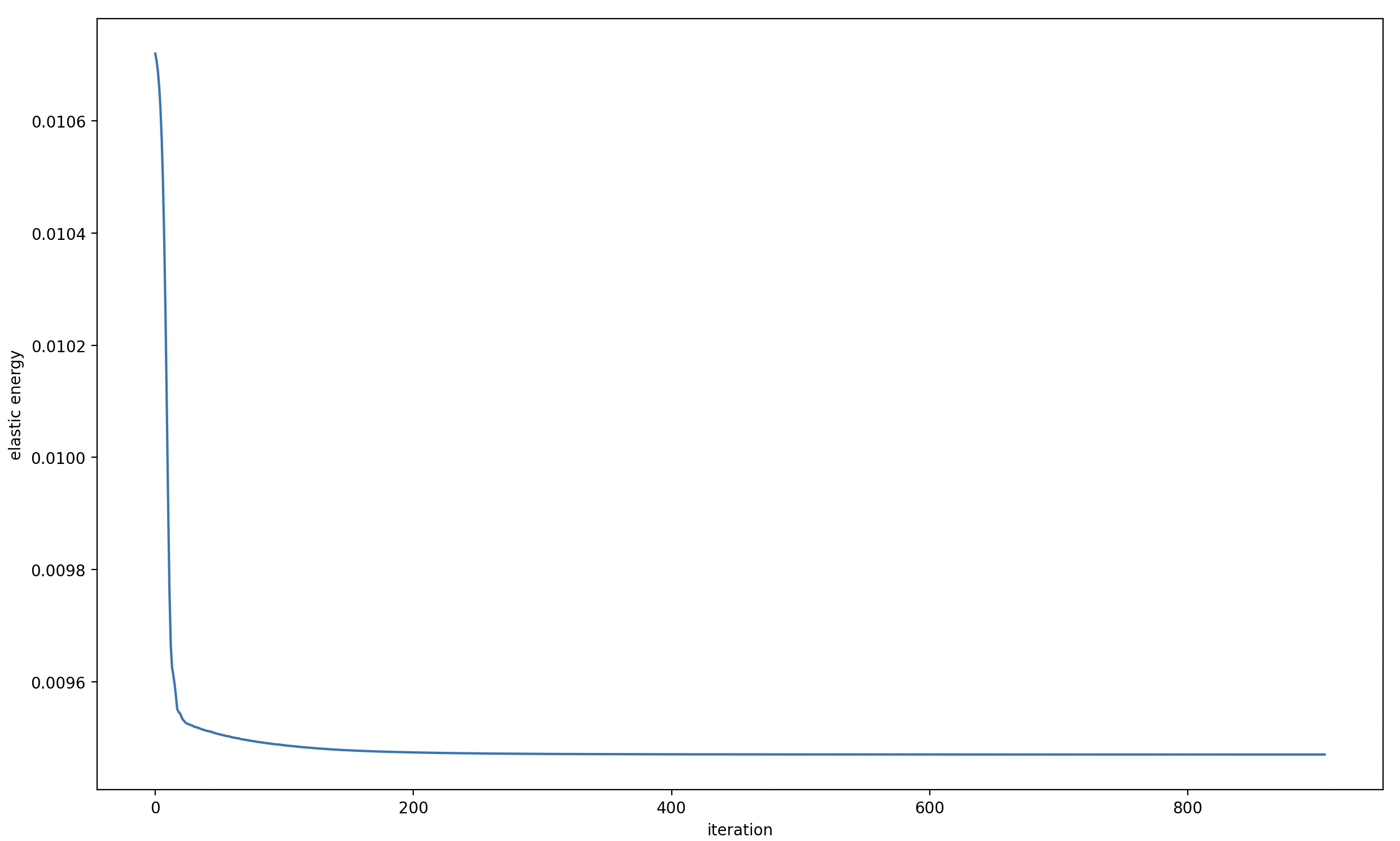} 
		\includegraphics[width=0.35\textwidth]{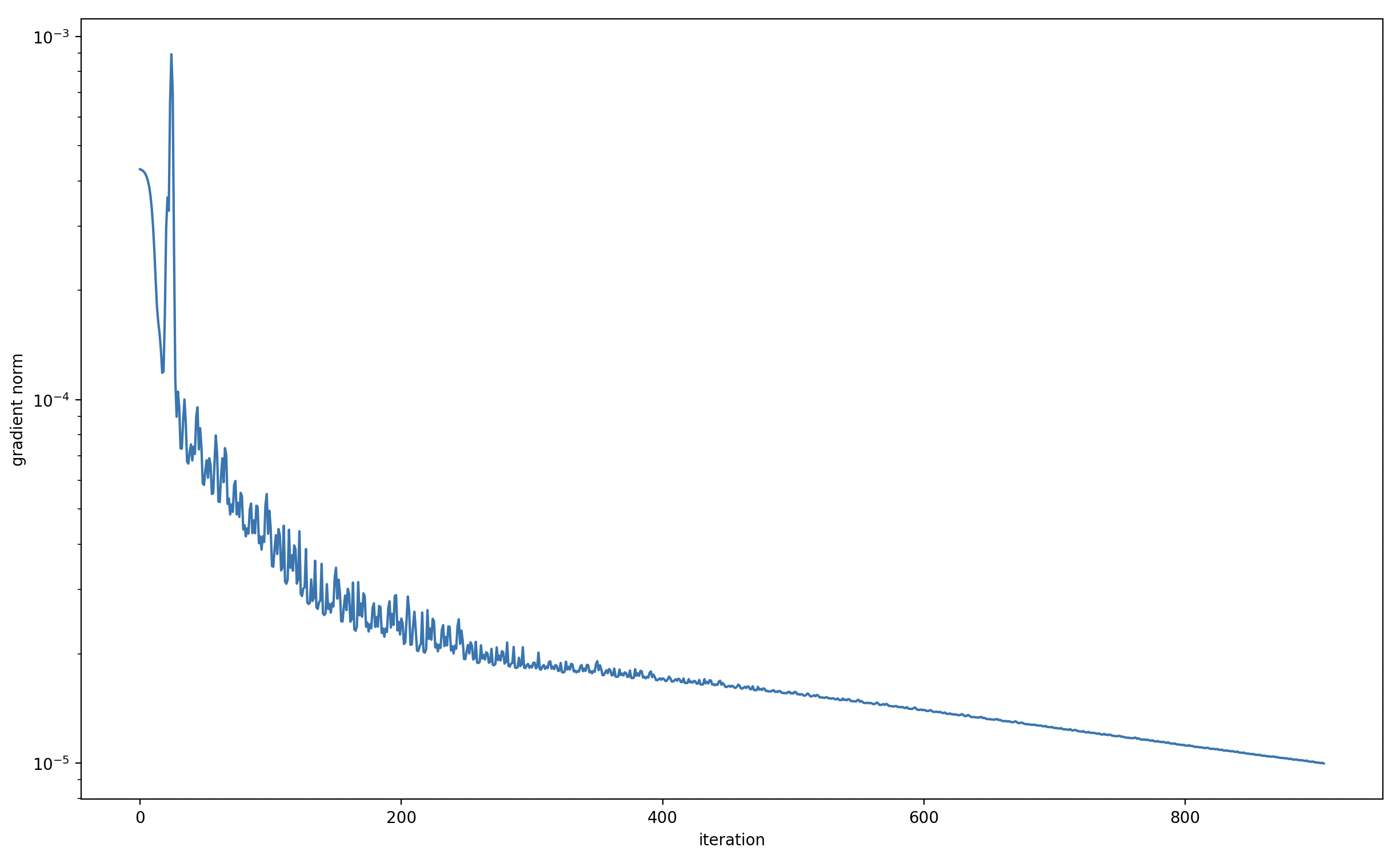} 
	
	\caption{
		Verification of the analytic minimal energy from Example \ref{example}. The final energy of the path straightening is $9.470328\cdot 10^{-3}$, the analytically computed one is $9.470363\cdot 10^{-3}$.
	}
	
	\label{fig:verification}
	
\end{figure}

The first example verifies the calculations done in Example \ref{example}. Recall, that for this example the basepoint-parameter is chosen to be 0. For the standard deformation we match the two latitudinal curves
\begin{align*}
	u_0(t)=\left(\cos(0.2)\cos\left(\frac{\pi}{4} t\right),\:\cos(0.2)\sin\left(\frac{\pi}{4} t\right),\:\sin(0.2)\right)
\end{align*}
and
\begin{align*}
	u_1(t)=\left(\cos(0.8)\cos\left(\frac{\pi}{4} t\right),\:\cos(0.8)\sin\left(\frac{\pi}{4} t\right),\:\sin(0.8)\right).
\end{align*}
Recording to Example \ref{example}, the minimizing energy in this case is
\begin{align*}
	\min\limits_{u\in\mathcal{A}_{u_0,u_1}}E(u)=\frac{\pi}{8}\left(\sqrt{\cos(0.8)}- \sqrt{\cos(0.2)}\right)^2 \approx 9.470363\cdot 10^{-3}.
\end{align*}
For the discretization of $n=50$ and $m=50$ the resulting final energy is $E(u_\text{opt})=
9.470328\cdot 10^{-3}$. The corresponding matching between $u_0$ and $u_1$ together with the energy and gradient progression can be seen in Figure \ref{fig:verification}.

Next, we look at a latitudinal to longitudinal matching for the identity deformation for different parameters. For the intrinsic elastic energy on $S^2$ this was also done in \cite{LeBrigant2019}, where the base-point parameter is $\lambda=1$. We show the matching for the extrinsic elastic energy for different basepoint-parameters. The discretization is chosen by $n=40$ and $m=40$. One can observe that the matching with respect to the extrinsic energy for the basepoint-parameter $\lambda=1$ is visually closer to the $L^2$-geodesic than for the intrinsic energy analyzed in \cite{LeBrigant2019}. A possible explanation is that the parallel transport of $q$ along $s$ gives zero elastic energy whereas in the extrinsic case the normal curvature of the sphere still contributes to the elastic energy. This results in different balances between the basepoint and elastic energy for the intrinsic and extrinsic case. However, it is worth mentioning that the matching is also dependent on the choice of the parametrization of the initial and final curve.

\begin{figure}[ht]
	\centering
	\hspace*{-0.6cm}
	\begin{tabular}{ccccc}
		$L^2$-geodesic &
		\textbf{$\lambda=0.1$} &
		\textbf{$\lambda=0.5$} &
		\textbf{$\lambda=1.0$}&
		$s$
		\\
		\includegraphics[width=0.22\textwidth]{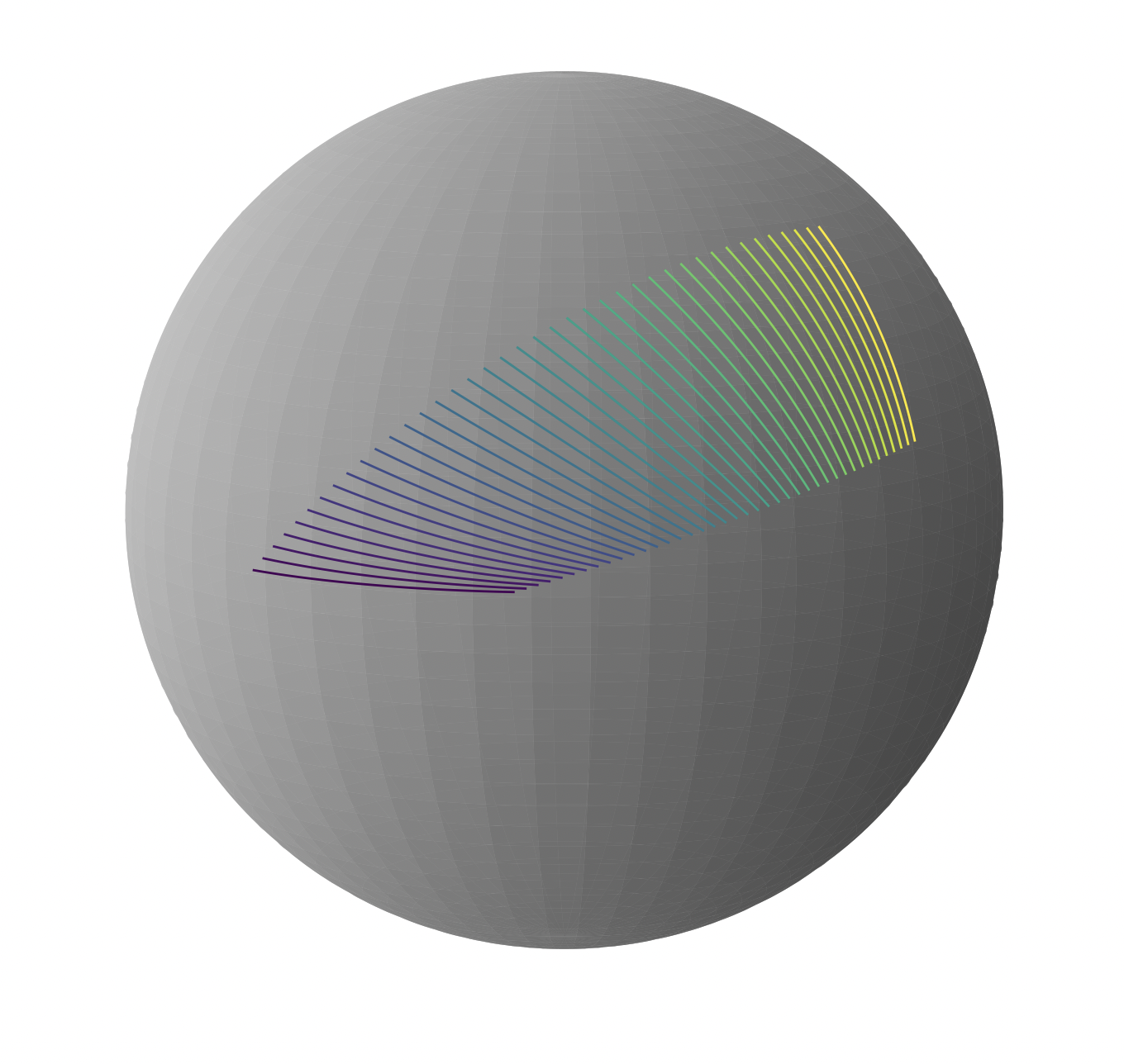} &
		\includegraphics[width=0.22\textwidth]{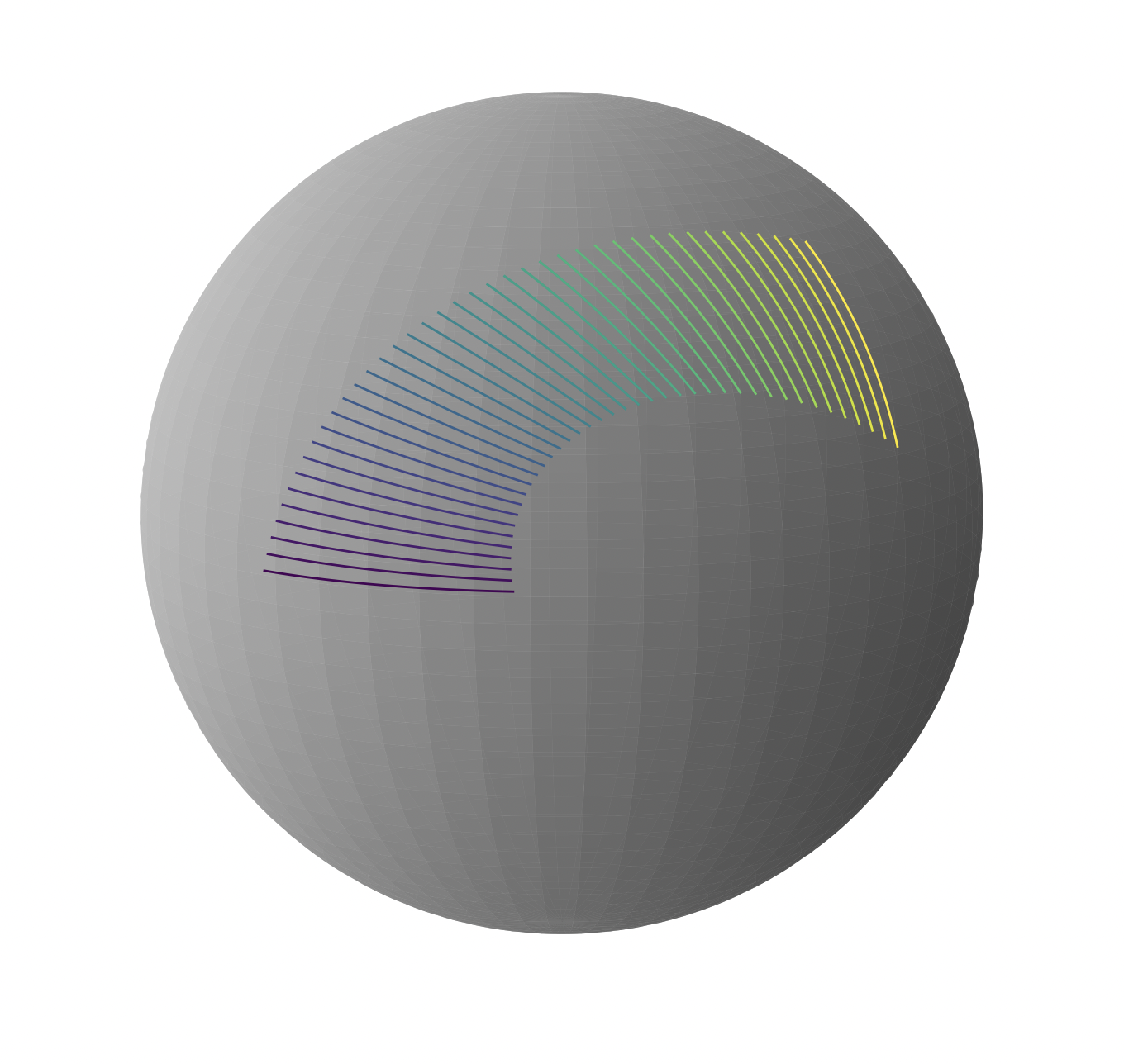} &
		\includegraphics[width=0.22\textwidth]{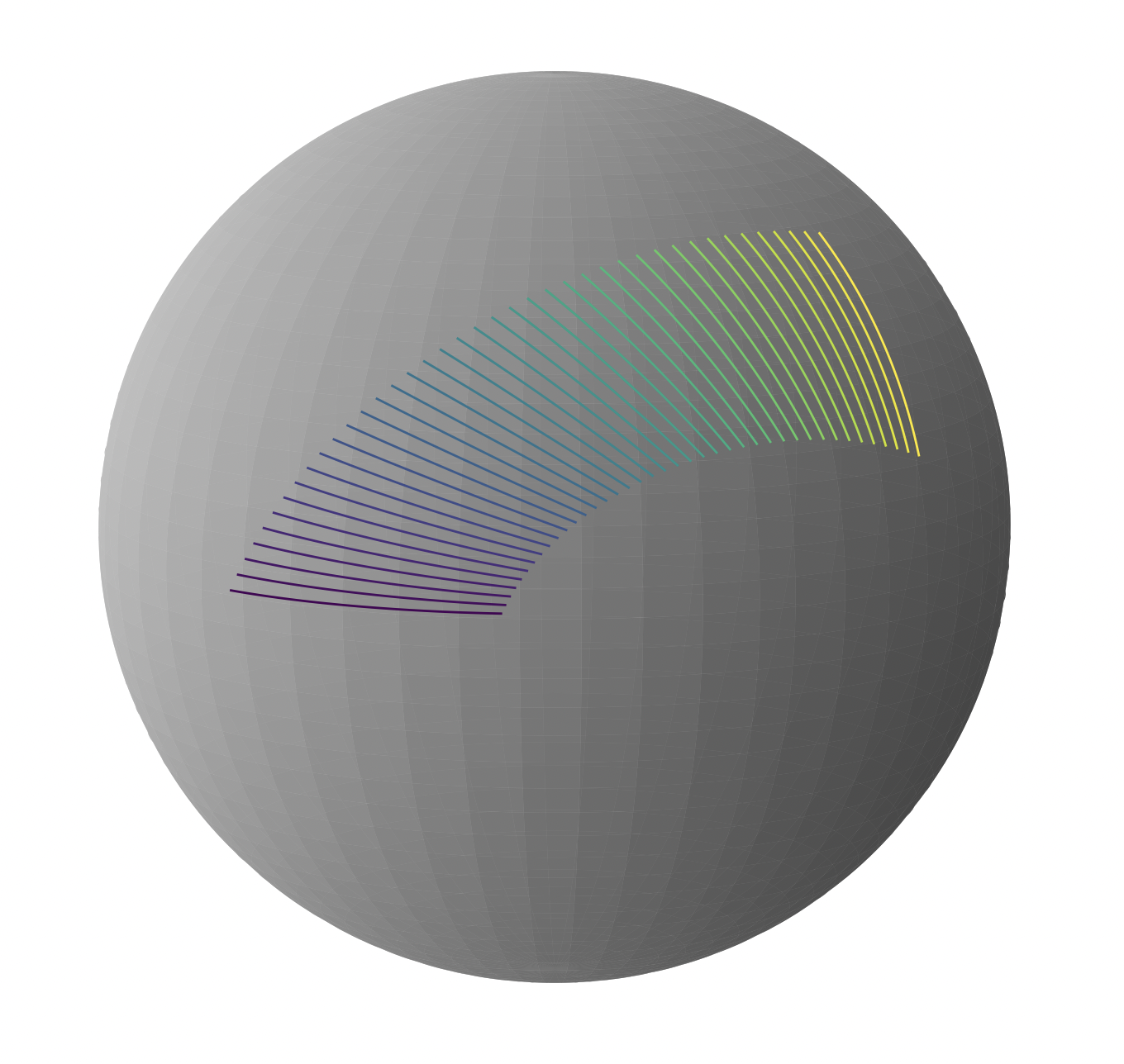} &
		\includegraphics[width=0.22\textwidth]{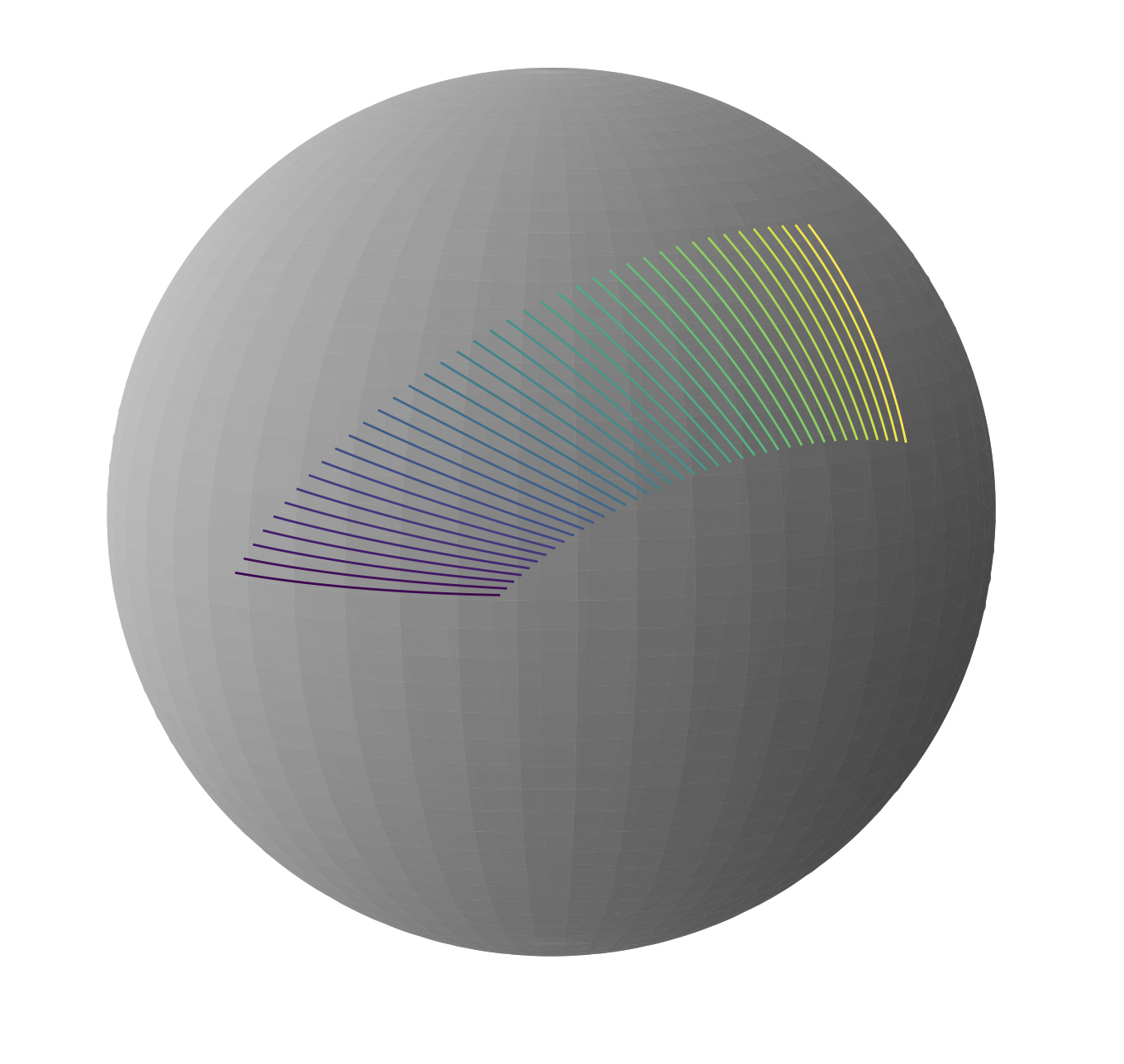} &
		\includegraphics[height=0.15\textheight]{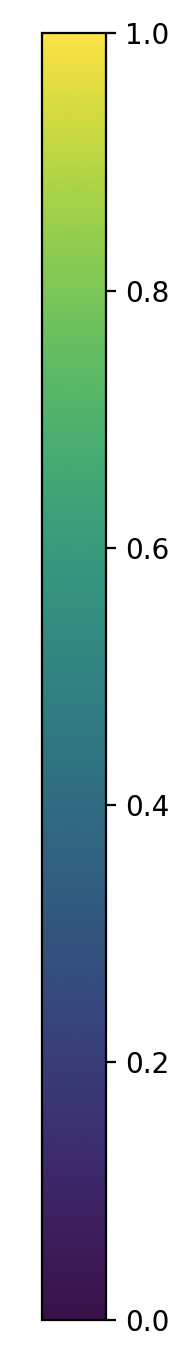}
	\end{tabular}
	
	\caption{
		Latitudinal-to-longitudinal curve matching. The initial curve is shown in purple and the final curve in yellow, where the basepoint is on the left-hand side of the initial curve. The first column shows the initial path given by the $L^2$-geodesic on $S^2$, while the remaining columns show the corresponding minimizers of $E$ for $\lambda=0.1$, $\lambda=0.5$, and $\lambda=1.0$.
	}
	
	\label{fig:standard-matching1}
	
\end{figure}
For the third experiment we chose the bump deformation given in \ref{bump} with width $w=0.05$ and height $h=0.5$. The experiment shows the deformation-dependent behavior of the initial curve which tries to move around the bump in order to match the final curve with avoidance of higher elastic energy induced by the bump. The discretization was chosen to be $n=50$ and $m=30$.

\begin{figure}[ht]
	\centering
	
	\begin{tabular}{ccccc}
		$s=0$ & $s=0.25$ & $s=0.5$ & $s=0.75$ & $s=1$
		\\[0.4em]
		\includegraphics[width=0.18\textwidth,
		trim=4.5cm 4.5cm 4.5cm 4.5cm,clip]{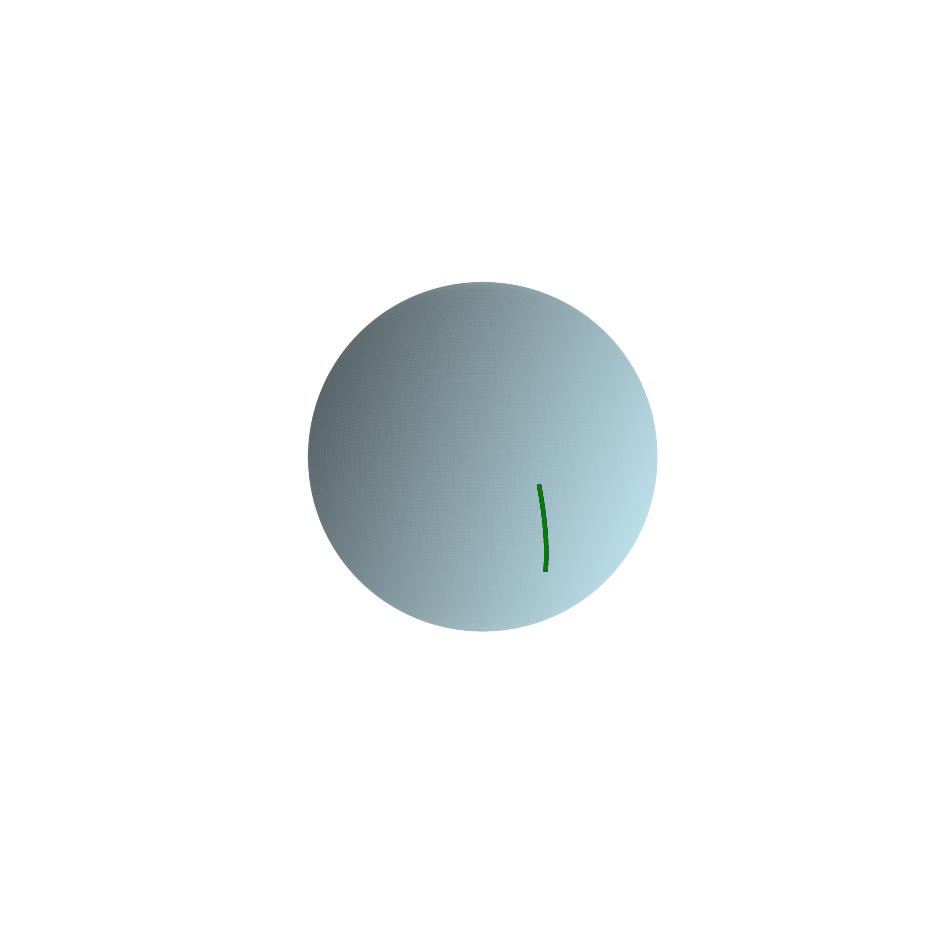} &
		\includegraphics[width=0.18\textwidth,
		trim=4.5cm 4.5cm 4.5cm 4.5cm,clip]{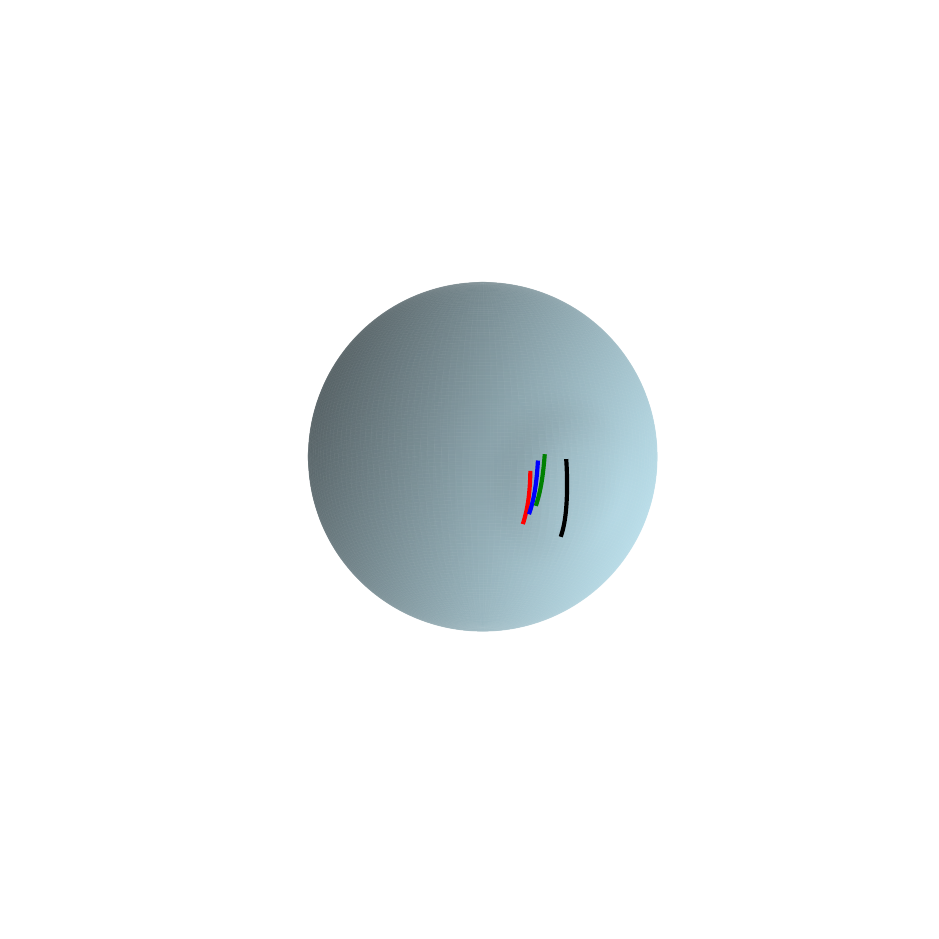} &
		\includegraphics[width=0.18\textwidth,
		trim=4.5cm 4.5cm 4.5cm 4.5cm,clip]{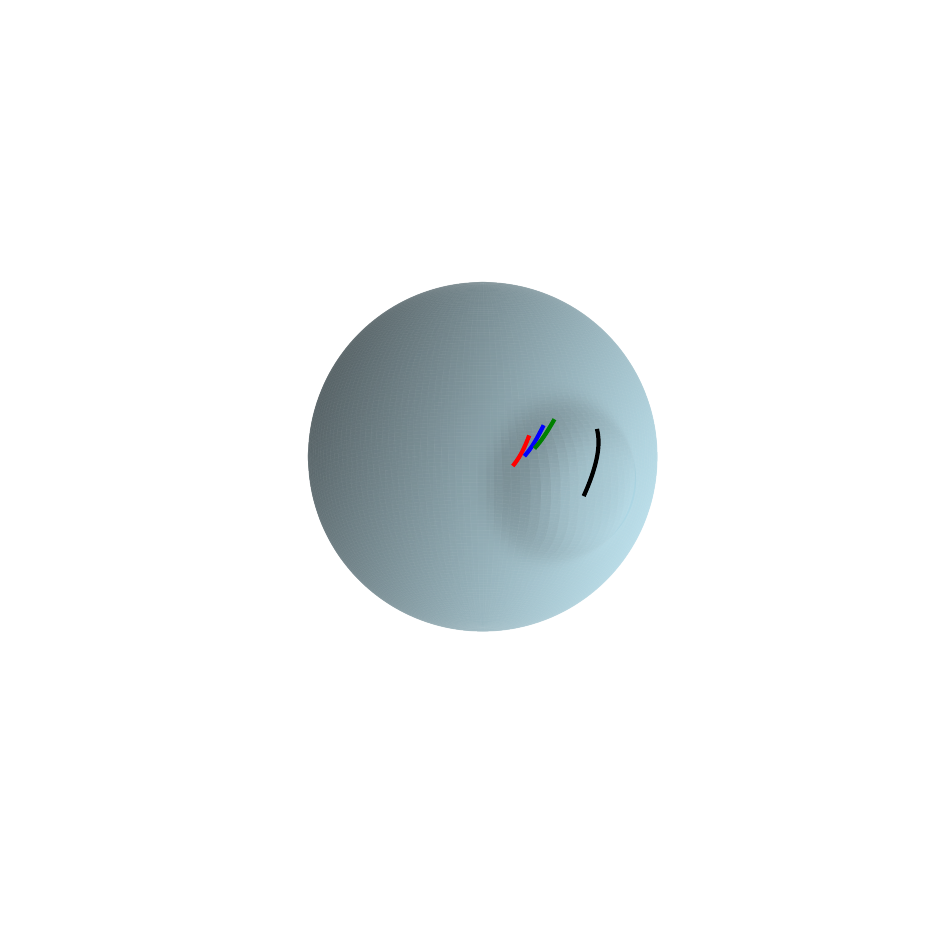} &
		\includegraphics[width=0.18\textwidth,
		trim=4.5cm 4.5cm 4.5cm 4.5cm,clip]{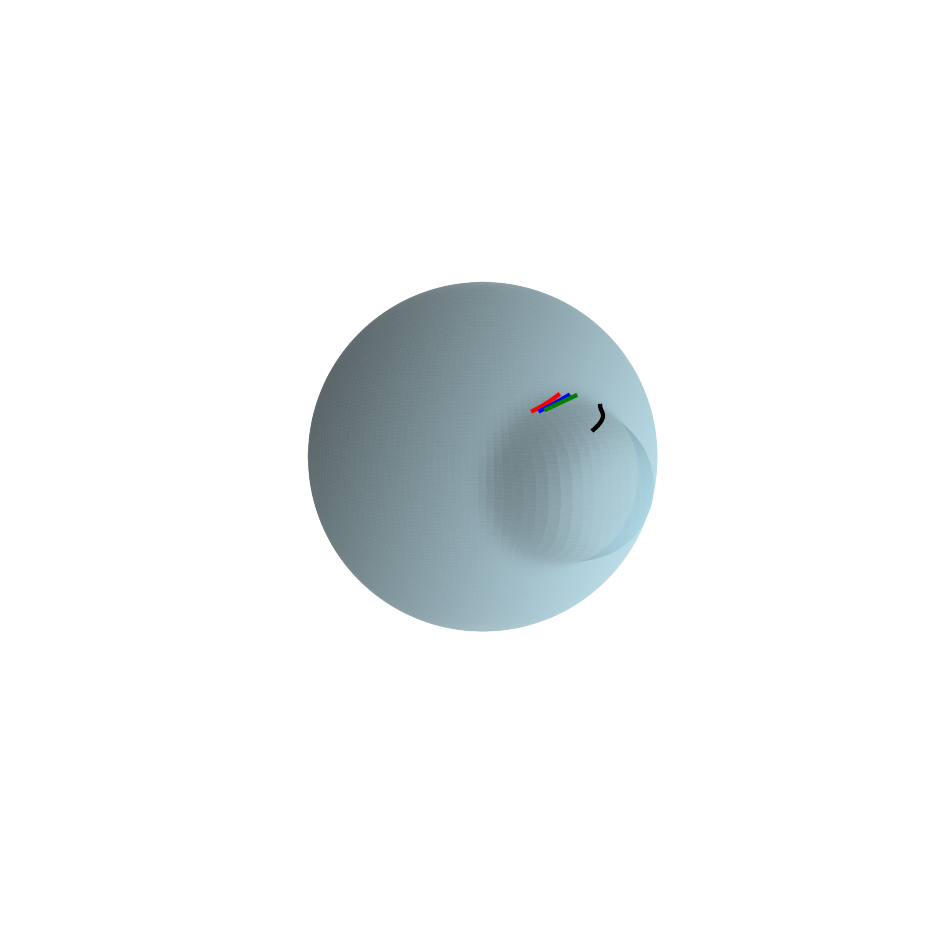} &
		\includegraphics[width=0.18\textwidth,
		trim=4.5cm 4.5cm 4.5cm 4.5cm,clip]{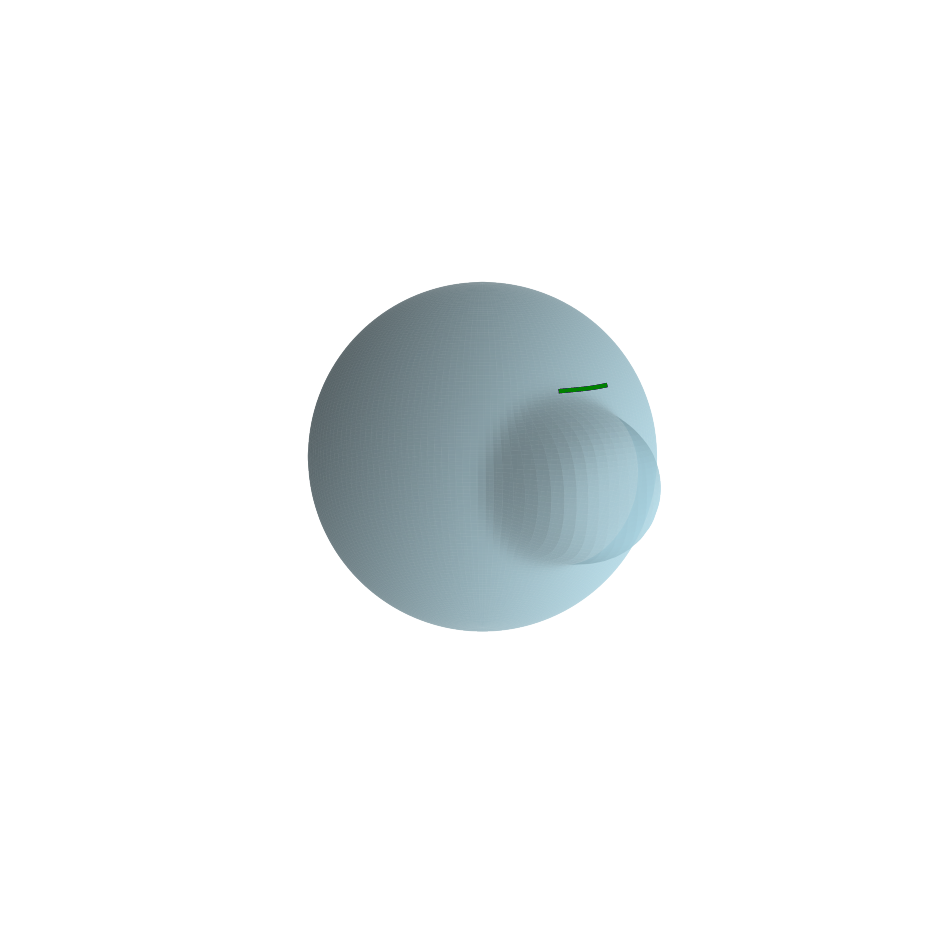} 
		\\[0.5em]
		\includegraphics[width=0.18\textwidth,
		trim=4.5cm 4.5cm 4.5cm 4.5cm,clip]{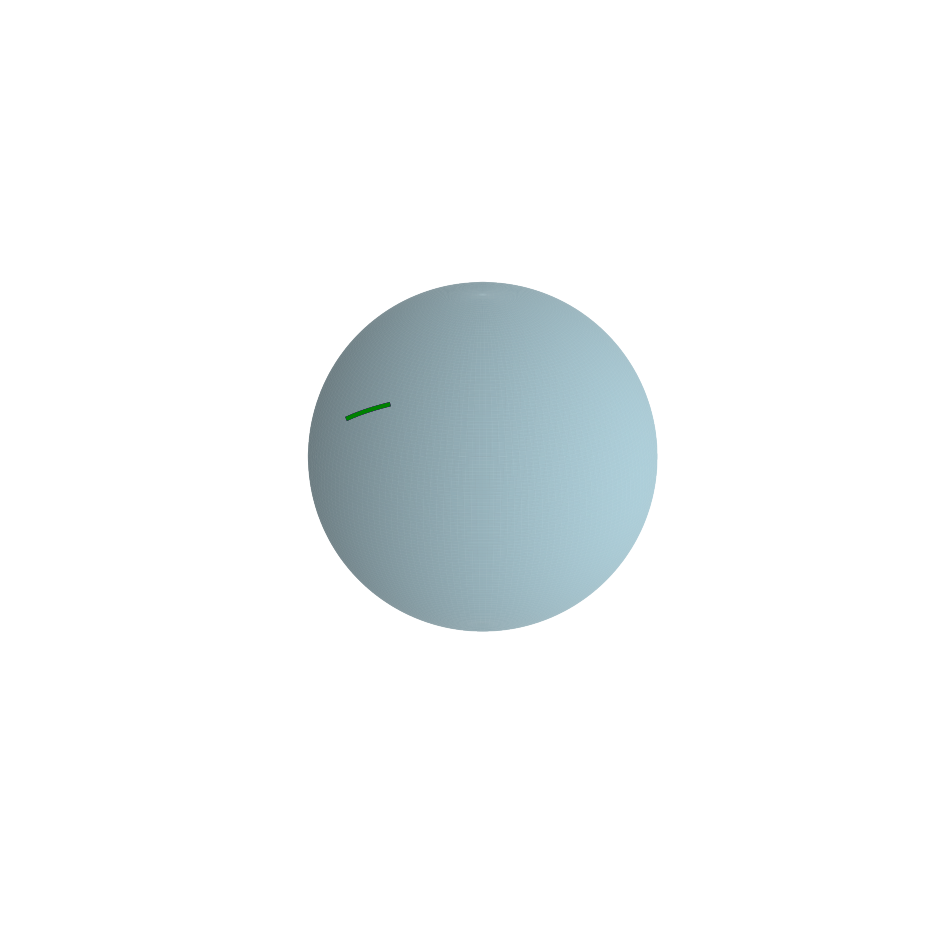} &
		\includegraphics[width=0.18\textwidth,
		trim=4.5cm 4.5cm 4.5cm 4.5cm,clip]{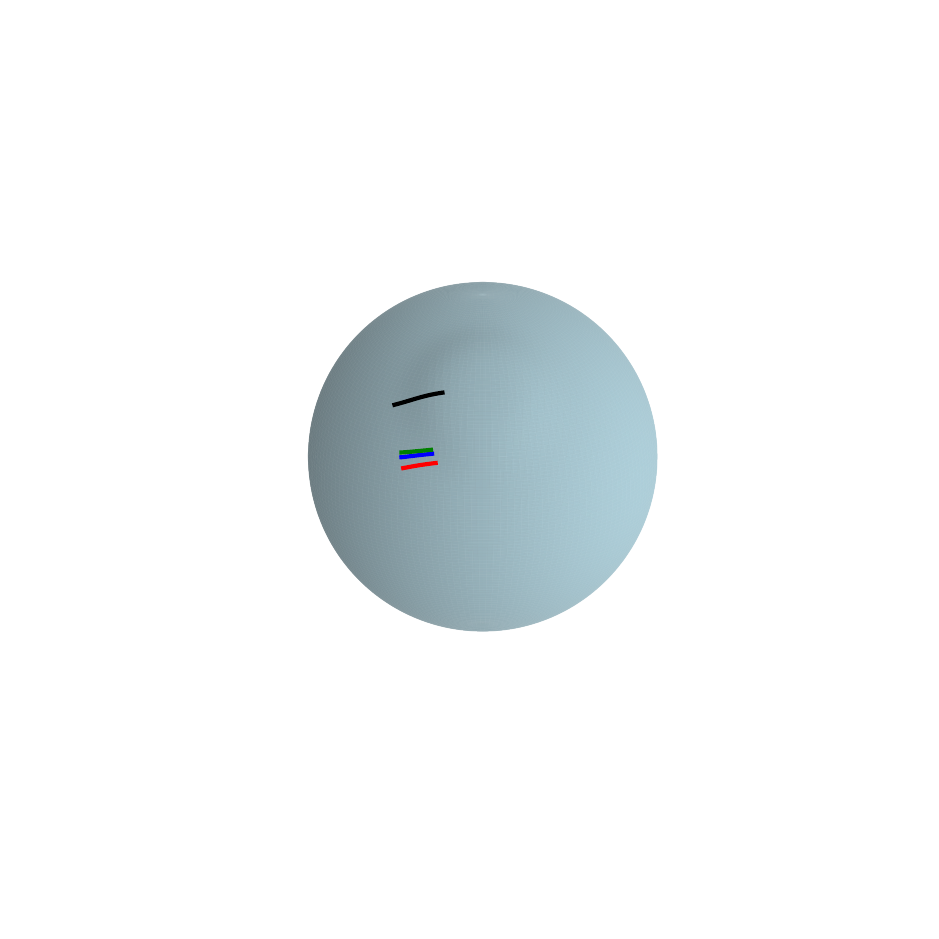} &
		\includegraphics[width=0.18\textwidth,
		trim=4.5cm 4.5cm 4.5cm 4.5cm,clip]{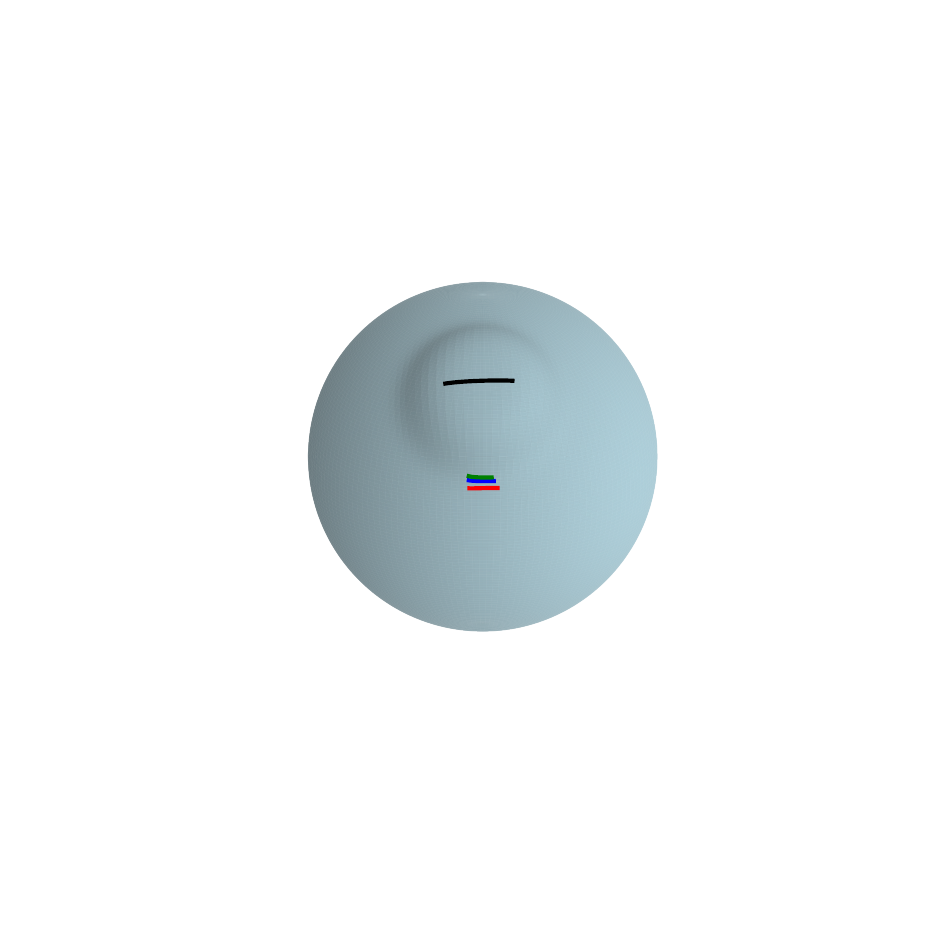} &
		\includegraphics[width=0.18\textwidth,
		trim=4.5cm 4.5cm 4.5cm 4.5cm,clip]{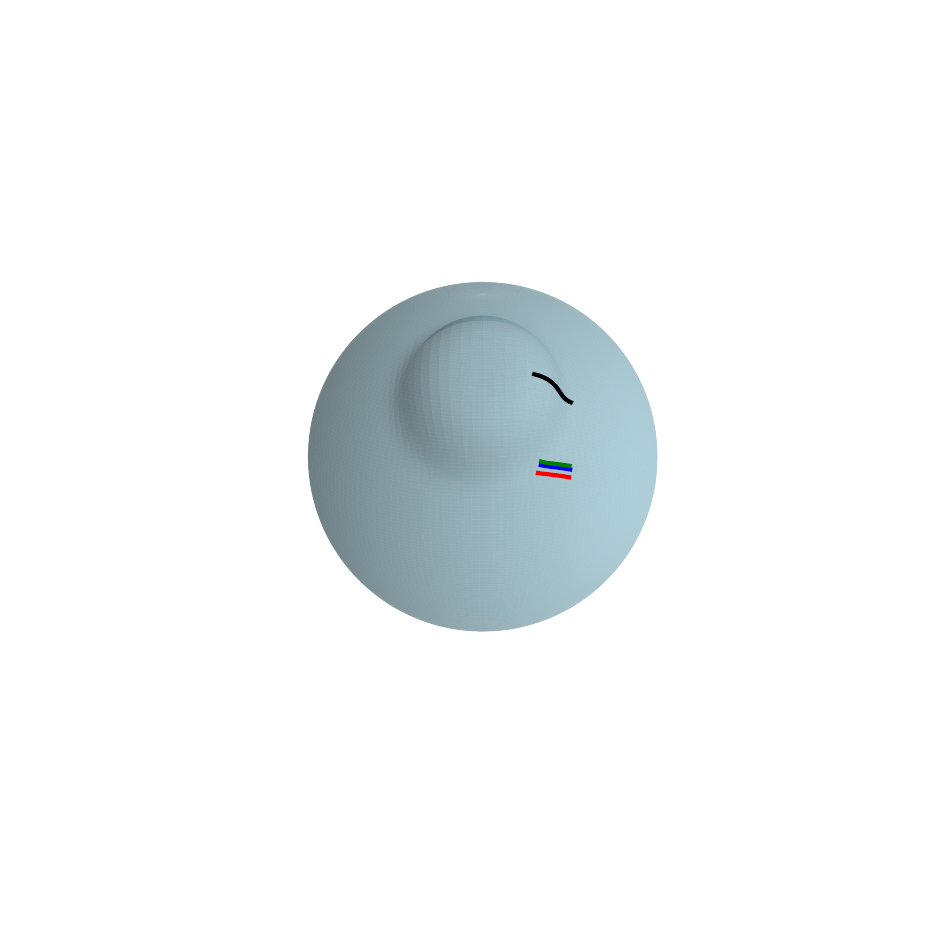} &
		\includegraphics[width=0.18\textwidth,
		trim=4.5cm 4.5cm 4.5cm 4.5cm,clip]{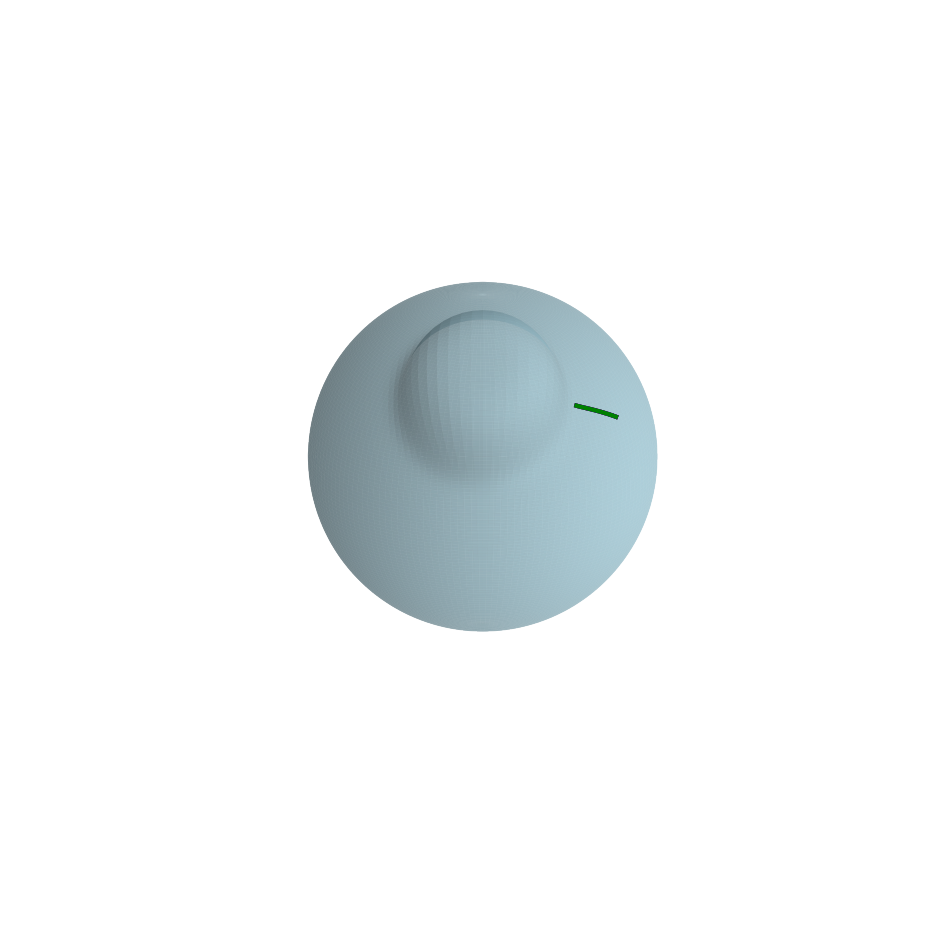} 
	\end{tabular}
	
	\caption{
		Evolution of two initial curves under the radial bump deformation. 
		The columns correspond to increasing values of the deformation parameter $s$.
		The initial path of curves is shown in black, the minimizers of $E$ for $\lambda=0.1$, $\lambda=0.5$ and $\lambda=1$ are shown in red, blue and green, respectively.}
	\label{fig:three-curve-deformations}
\end{figure}

\paragraph{Optimization problem 2.}
For the second problem we choose another smooth deformation in order to demonstrate the idea of minimizers of this kind of problem.
We consider a volcano-shaped radial deformation centered at
$e_1=(1,0,0)\in S^2$. It is given fo $u=(x,y,z)\in S^2$ by
\begin{align}
	F_s(u)=r(s,u)u,
\end{align}
where
\begin{align*}
	r(s,u)
	=
	1+h\sin^2(0.5\pi s)
	\mathrm{e}^{
	-\frac{(2(1-x)-d^2)^2}{8d^2w^2}}.
\end{align*}
Here, $h>0$ controls the height of the deformation, $d>0$ the radius of the rim around $e_1$, and $w>0$ its width. In contrast to the localized bump deformation, the radial function is maximal on the ring $\norm{u-e_1}_2=d$, thereby producing a crater-like region surrounded by a circular ridge. 
To prevent the initial curve from shrinking towards a
point, we impose a prescribed length $\ell>0$ using
a quadratic penalty term
\begin{align*}
	E_{\mathrm{pen}}(u)
	=\frac{\mu}{2}(L(u)-\ell)^2,
\end{align*}
where $L(u)$ denotes the discrete length of the initial
curve and $\mu>0$ is the penalty parameter.
The Euclidean gradient is modified by adding
$\nabla E_{\mathrm{pen}}(u)$ before computing
the Sobolev gradient.
 The computed curves tend to move towards regions in which the prescribed surface deformation induces only small elastic changes. For the chosen target lengths, the resulting curves are located inside the crater, along the rim, or outside the volcano. The solutions corresponding to the smaller and larger target lengths exhibit nearly vanishing energies, whereas the curve located along the rim retains a larger deformation energy. The results illustrate the dependence of the optimized initial placement on the prescribed target length and the underlying surface deformation.

\begin{figure}[ht]
	\centering
	
	\begin{tabular}{ccccc}
		$s=0$ & $s=0.25$ & $s=0.5$ & $s=0.75$ & $s=1$
		\\[0.4em]
		\includegraphics[width=0.18\textwidth]{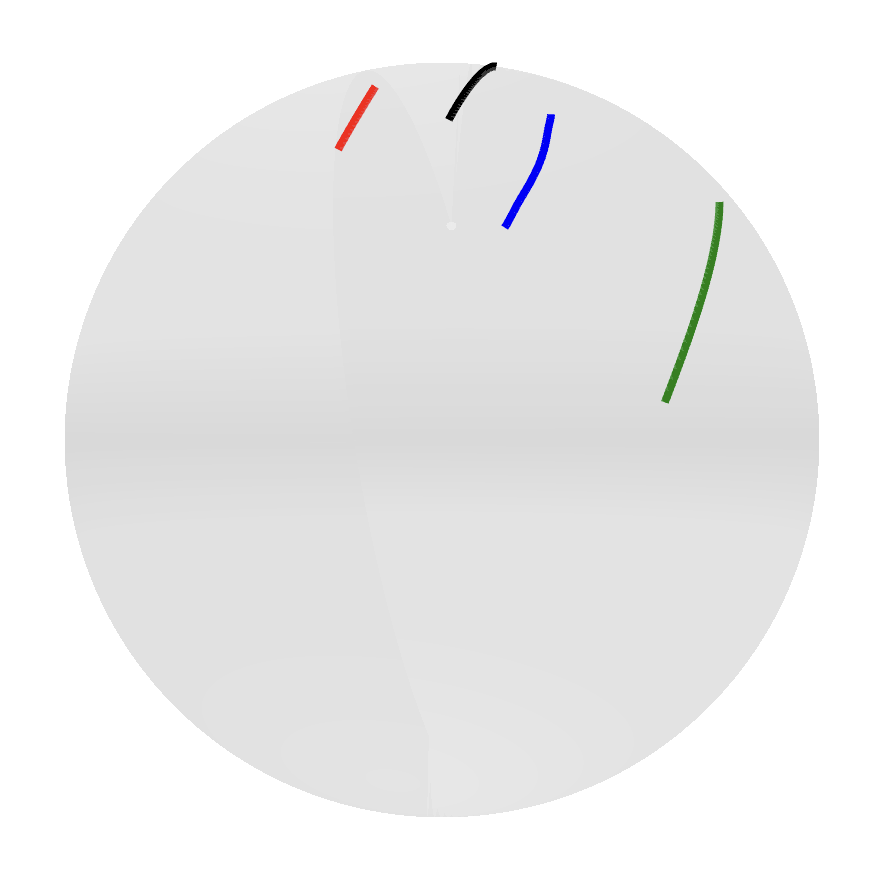} &
		\includegraphics[width=0.18\textwidth]{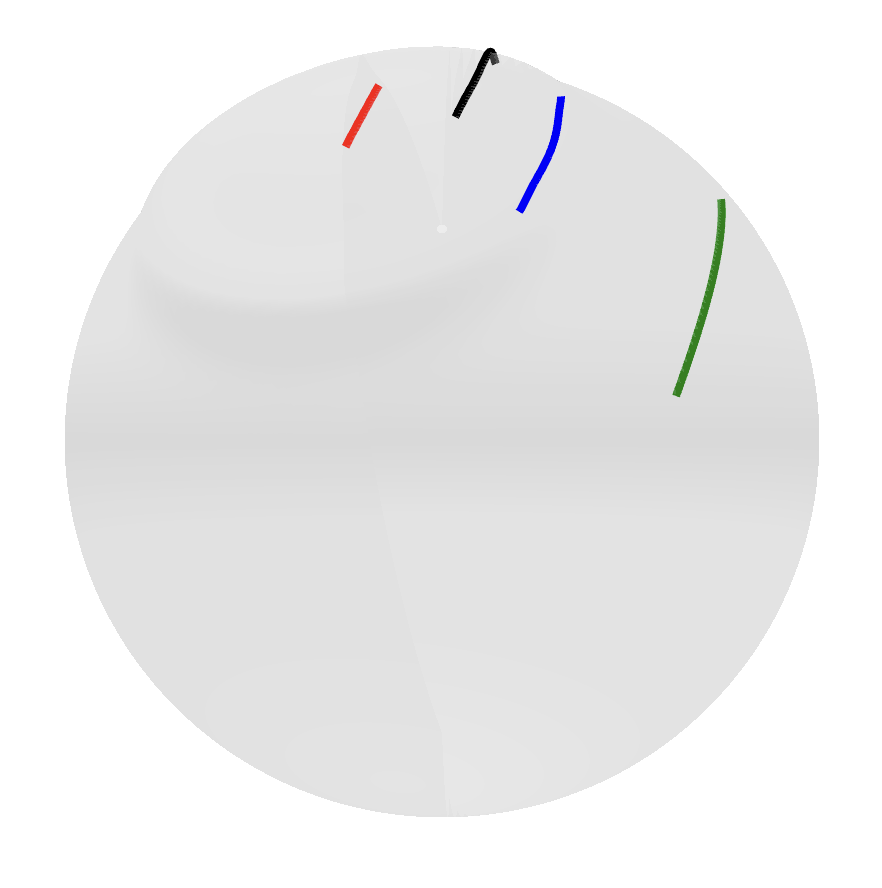} &
		\includegraphics[width=0.18\textwidth]{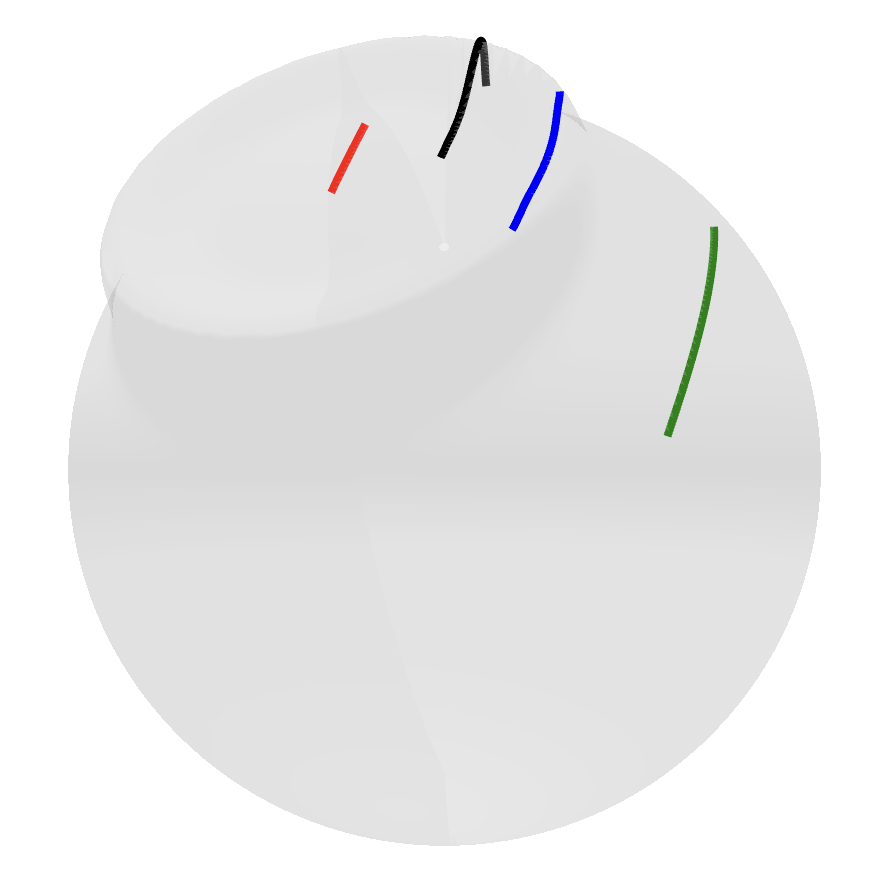} &
		\includegraphics[width=0.18\textwidth]{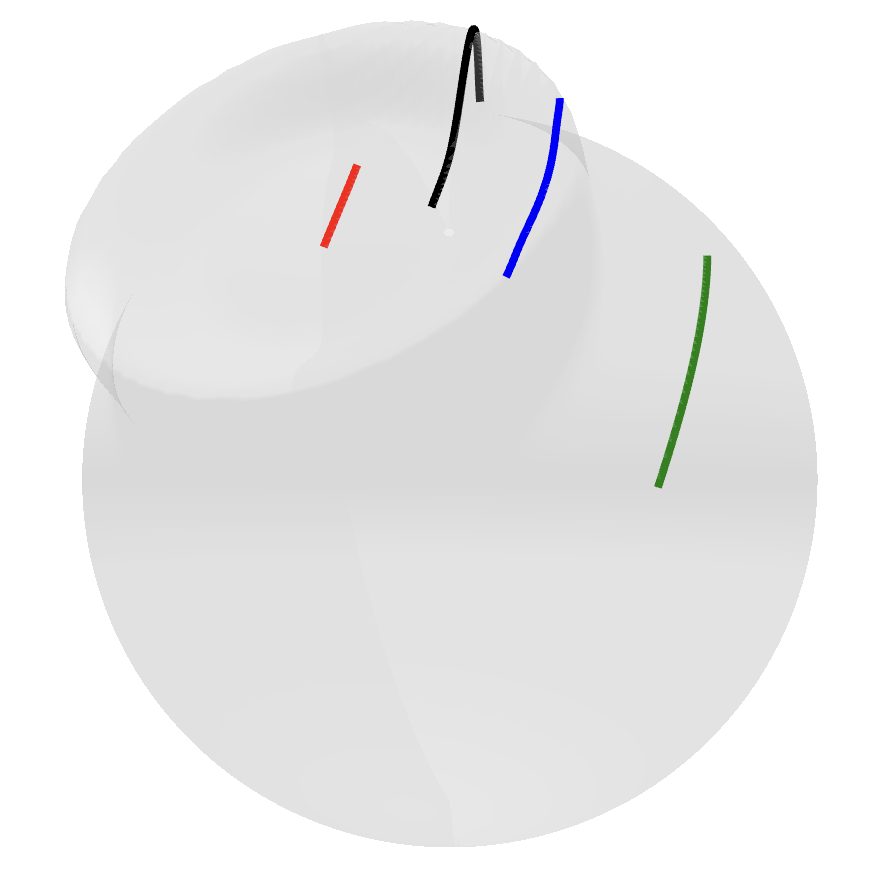} &
		\includegraphics[width=0.18\textwidth]{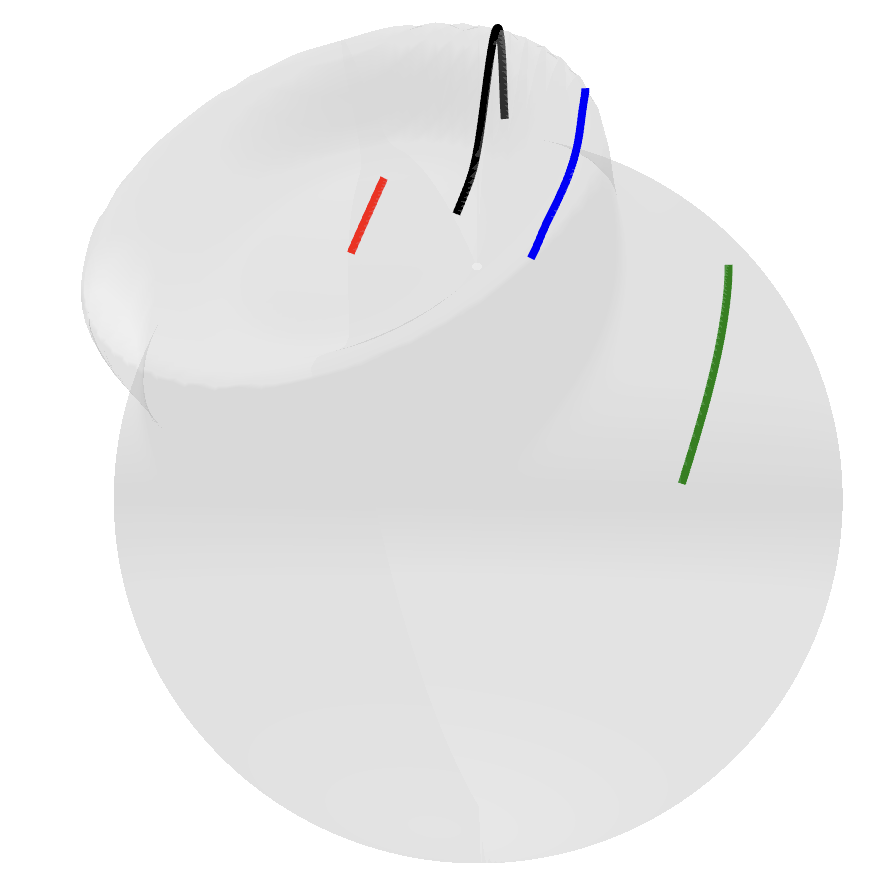}
	\end{tabular}
	
	\caption{
		Optimization of the black initial curve for optimization problem 2.
		The minimizers of $E$ for $\ell=0.3$, $\ell=0.5$ and $\ell=0.7$ are shown in red, blue and green, respectively.
	}
	\label{fig:volcano}
\end{figure}
\section{Conclusion}
\label{sec:conclusion}

We introduced a variational framework for the deformation and matching of curves along prescribed surface deformations, motivated by the geometry of nonlinear flag manifolds. Using the square-root velocity transform, we formulated an elastic energy for curves constrained to evolving surfaces and derived its differential and corresponding gradient equations. Furthermore, we presented a numerical approach for minimizing the energy and illustrated its behavior for different surface deformations.

Several questions remain open for future research. A natural direction is to further investigate the relationship between the extrinsic formulation considered in this paper and intrinsic approaches based on the work of Le-Brigant in \cite{LeBrigant2017} and \cite{LeBrigant2019}.
Another direction is to extend the presented framework from parameterized to unparameterized curves. While the horizontal defect provides a measure of how closely computed paths satisfy the corresponding horizontality condition, a fully unparameterized formulation would require integrating different boundary parameterizations into the optimization procedure. Such an extension could provide a more intrinsic treatment of curve matching on evolving surfaces and clarify the relationship between the variational problem considered in this paper and the quotient geometry of nonlinear flag manifolds.

\bibliographystyle{plainnat}
\bibliography{references}

\end{document}